%% file: main.tex
\documentclass[11pt,letterpaper]{article}
\usepackage[margin=1in,footskip=0.4in]{geometry}
\usepackage{amsmath,amssymb,bm}
\usepackage{booktabs,graphicx}
\usepackage[round,authoryear]{natbib}
\usepackage[ruled,vlined,linesnumbered]{algorithm2e}
\usepackage[hidelinks]{hyperref}
\hypersetup{pdftitle={ORCA: The Objective Reduction Community Algorithm for nonlinear many-objective optimization problems},pdfauthor={Hongxuan Wang and Andrew Allman}}
\newcommand{\R}{\mathbb{R}}
\newcommand{\X}{\mathcal{X}}

\newcommand{\norm}[1]{\left\lVert #1 \right\rVert}
\newcommand{\trans}{\mathsf{T}}

\title{\Large\bfseries ORCA: The Objective Reduction Community Algorithm\\for nonlinear many-objective optimization problems}
\author{Hongxuan Wang \qquad Andrew Allman\\[0.35em]
  \normalsize Department of Chemical Engineering, University of Michigan, Ann Arbor, MI, USA\\
  \normalsize\href{mailto:allmanaa@umich.edu}{\texttt{allmanaa@umich.edu}}}
\date{}

\begin{document}
\maketitle

\begin{abstract}
Engineering decisions often involve many coupled objectives that represent different aspects of system performance and real-world impacts. As the number of objectives increases, the resulting Pareto frontier becomes significantly more challenging to rigorously generate and interpret. Objective reduction can alleviate these difficulties, but most existing approaches identify redundancy only after a representative solution set has been generated. Nonlinear models pose an additional challenge because objective relationships vary with location and are shaped by constraint geometry. This work introduces the Objective Reduction Community Algorithm (ORCA) for reducing objective dimensionality in nonlinear many-objective optimization without first constructing a Pareto approximation. The method combines principles from mixed integer nonlinear optimization with network theory to identify correlating objective groups directly from the optimization formulation. A projected-gradient sampling procedure generates feasible points, where objective orientations are evaluated relative to linearized constraint surfaces. The resulting pairwise interactions are aggregated into an objective correlation graph, whose communities guide objective grouping and subsequent reduction. By strategically sampling areas of feasible space most likely to be active in the Pareto frontier, the method captures nonlinear objective relationships that comparisons of unconstrained gradients can overlook. Benchmark studies with up to 20 objectives demonstrate recovery of prescribed groups and improved optimization performance after reduction. A carbon capture, utilization, and storage application shows how objective groupings change with operating and economic parameters, with conditional information-loss analysis supporting the selected groups.

\par\smallskip\noindent\textbf{Keywords.} {Multi-objective optimization; nonlinear optimization; dimensionality reduction; network theory}
\end{abstract}

\section{Introduction}
\label{sec:introduction}

Engineering design and operation in chemical processes, energy systems, and infrastructure often require balancing several measures of performance, including cost, emissions, safety, reliability, and resource use. These criteria are coupled through shared decisions, physical conservation laws, and operating limits. A change that improves one criterion may therefore support another in one region of the feasible set and oppose it in another. Multi-objective optimization represents these interactions through Pareto-efficient alternatives rather than a single optimum, allowing preferences to be introduced after the feasible tradeoffs have been characterized \citep{Miettinen1998NonlinearMOO,HakanenAllmendinger2021MOOEngineering,RangaiahFengHoadley2020Tutorial}. When the formulation contains four or more objectives, it becomes a many-objective problem. In these problems, identifying which objectives convey distinct tradeoff information becomes important for both computation and decision making.

As the objective count increases, Pareto dominance becomes less effective at distinguishing candidate solutions, and generating and interpreting a representative solution set becomes more demanding \citep{PurshouseFleming2007ManyConflicting,IshibuchiTsukamotoNojima2008Review}. Reference-direction and decomposition methods help address the search challenges in high-dimensional objective spaces \citep{DebJain2014NSGAIII,ZhangLi2007MOEAD}, but they do not by themselves determine which objectives convey distinct tradeoff information. Objective reduction addresses this issue by selecting representative objectives or organizing related objectives into groups. Existing approaches use dominance preservation, principal component analysis, nonlinear dependence measures, and objective aggregation \citep{BrockhoffZitzler2009ObjectiveReduction,SaxenaEtAl2013ObjectiveReduction,deFreitasFlemingGuimaraes2015AggregationTrees,LiangEtAl2018MIC}.These methods differ in the information they preserve, but many infer objective relationships from values evaluated on a sampled solution set. For computationally expensive nonlinear engineering models, generating those samples can already incur a substantial part of the cost that objective reduction is intended to avoid. This motivates identifying objective relationships directly from the formulation before constructing a high-dimensional Pareto approximation.

A formulation-based analysis must account for constraints as well as objective functions. One simple first-order baseline is the cosine similarity between the normalized gradients of two objectives at a common point, referred to here as raw gradient cosine. A positive value indicates that the unconstrained local descent directions are aligned, a negative value indicates opposition, and a value near zero indicates orthogonality. This calculation is inexpensive and does not require Pareto solutions, but it uses only the objective Jacobian and therefore describes unconstrained local directions. Related first-order multicriteria methods also use objective gradients to construct local descent directions \citep{FliegeSvaiter2000SteepestDescent,Desideri2012MGDA}. In constrained problems, however, the locally feasible directions can differ substantially from the raw gradients because they do not account for how constraints restrict the corresponding improvement directions. Equality constraints representing conservation laws, such as material and energy balances, must hold at every feasible point, while active inequality constraints further restrict locally feasible directions. Consequently, objectives that appear unrelated from their gradients alone can become coupled through the feasible geometry. A previously developed linear objective dimensionality reduction method uses constraint information to construct an objective correlation graph and identify groups through community detection \citep{RussellAllman2023Sustainable}. Related applications examine changing cost and emissions relationships in demand response and objective grouping under uncertain sustainability conditions \citep{WangAllman2024DemandResponse,WangAllman2024UncertainObjectives,Wang2026MachineLearning}.

Building on this foundation, this work introduces the Objective Reduction Community Algorithm, ORCA, for identifying objective groups that can support dimensionality reduction in nonlinear many-objective optimization problems, drawing inspiration from the use of local linearizations in outer approximation \citep{DuranGrossmann1986OuterApproximation,FletcherLeyffer1994OuterApproximation}. Nonlinearity makes objective gradients and constraint normals location dependent, so a single local description cannot represent interactions across the feasible region. ORCA combines first-order objective and constraint information at selected feasible points with community detection to identify objective groups without first generating a Pareto approximation. The resulting groups provide a basis for reducing the objective dimension in subsequent optimization. This formulation-based perspective accounts for nonlinear constraint effects that comparisons of objective gradients alone can overlook.

The main contributions of this work are twofold: first, we develop a framework for identifying nonlinear objective groups before Pareto optimization. Next, the efficacy of how these groups support dimensionality reduction across benchmark and engineering problems is evaluated. The remainder of this paper is structured as follows: Section~2 reviews critical concepts in multi-objective optimization, objective reduction, outer approximation, and community detection most relevant to this work. Section~3 presents the objective reduction methodology, first reviewing our existing linear dimensionality reduction method and then introducing the nonlinear ORCA methodology. Section~4 assesses the performance of the algorithm on several case studies: first, an illustrative four-objective problem with an ellipsoidal constraint. We then analyze performance on the benchmark DTLZ5, DTLZ6, and DTLZ9 problems as well as a practically relevant nonlinear carbon capture, utilization, and storage (CCUS) supply chain optimization problem under two parameter conditions. Finally, Section~5 summarizes the conclusions and directions for future work.

\section{Background and related work}
\label{sec:background}

\subsection{Pareto optimization and the many-objective burden}

For a feasible region $\X\subseteq\R^p$, a continuous many-objective minimization problem takes the form
\begin{equation}
\min_{x\in\X}\; \bm f(x)
=\min_{x\in\X}\;\bigl(f_1(x),\ldots,f_M(x)\bigr).
\label{eq:maop}
\end{equation}
Unlike a single-objective problem, Eq.~\eqref{eq:maop} generally does not identify a single preferred solution when $M>1$ unless preference information is supplied, because improving one objective can require sacrificing another. Pareto dominance provides a partial ordering for describing the alternatives that remain relevant before those preferences are known. For two feasible decisions $x,y\in\X$, $y$ dominates $x$ if $f_i(y)\leq f_i(x)$ for every objective and the inequality is strict for at least one objective. A feasible decision $x^*$ is Pareto efficient when no other feasible decision dominates it. Its image $\bm f(x^*)$ is a nondominated objective vector, and the collection of all such vectors forms the Pareto front. Each point on this front therefore represents an alternative for which no objective can be improved without worsening at least one other objective. The computational task is to obtain a sufficiently informative representation of this tradeoff set and then select a preferred alternative \citep{Miettinen1998NonlinearMOO,EmmerichDeutz2018Tutorial,HakanenAllmendinger2021MOOEngineering}.

Scalarization converts the vector problem into a sequence of scalar optimization problems that can be handled by established nonlinear or mixed-integer solvers. The weighted-sum formulation solves
\begin{equation}
\min_{x\in\X}\;\sum_{i=1}^{M}w_i\bar f_i(x),
\qquad w_i>0,\quad \sum_{i=1}^{M}w_i=1,
\label{eq:weighted_sum_background}
\end{equation}
where $\bar f_i$ denotes a suitably scaled objective. Its main attraction is that it leaves the feasible set unchanged and every global solution obtained with a strictly positive weight vector is Pareto efficient. Varying the weights can trace supported portions of the Pareto front, but the effective preferences depend on objective scaling and unsupported efficient points on nonconvex fronts may not be recovered \citep{MarlerArora2010WeightedSum}. The $\varepsilon$-constraint method instead chooses one objective $f_r$ as the scalar objective and converts the others into bounds,
\begin{equation}
\min_{x\in\X}\; f_r(x)
\quad\text{subject to}\quad
f_i(x)\leq \varepsilon_i,\quad i\neq r.
\label{eq:epsilon_constraint_background}
\end{equation}
By varying the $\varepsilon_i$ values, this formulation can explore nonconvex regions that weighted sums may miss. Augmented variants introduce a small secondary term based on constraint slacks to remove weakly efficient solutions and improve tie breaking \citep{Mavrotas2009EpsilonConstraint}. Normal-boundary intersection provides another deterministic construction intended to improve the distribution and scale independence of sampled Pareto points \citep{DasDennis1998NBI}. These methods are attractive when model derivatives and solver structure can be exploited, but a broad Pareto approximation still requires many scalarized solves, and the number of parameter combinations grows rapidly with the number of objectives.

Population-based methods seek many efficient solutions in one optimization run. NSGA-III uses reference directions to maintain diversity in many-objective spaces, while MOEA/D decomposes the vector problem into a collection of scalar subproblems associated with different search directions \citep{DebJain2014NSGAIII,ZhangLi2007MOEAD}. Such methods require less problem-specific mathematical structure and can provide broad coverage, although they often need many function evaluations and their selection mechanisms become less discriminating as the number of objectives increases \citep{PurshouseFleming2007ManyConflicting,IshibuchiTsukamotoNojima2008Review,LiWangZhangIshibuchi2018Comparative}. Mathematical and evolutionary approaches therefore offer complementary routes to Pareto approximation, but both face increasing computational and representational demands in many-objective settings.

This difficulty is especially relevant in engineering because the objective count can increase for substantive reasons. Process design and operation may distinguish capital cost, operating cost, energy demand, water use, multiple emissions categories, safety, reliability, and performance under uncertainty. Energy and carbon-management models similarly combine economic, environmental, infrastructure, and operational criteria across sources, technologies, transport links, and sinks \citep{RangaiahFengHoadley2020Tutorial,AllmanWang2026ManyObjectiveTools,RohEtAl2019CCUPaths,LeonzioFoscoloZondervan2019CO2SupplyChain}. These objectives share decision variables, physical balances, and capacity limits. Consequently, the stated number of objectives may exceed the number of genuinely distinct decision directions. At the same time, dominance relations distinguish fewer candidate solutions as $M$ grows, the number of reference directions needed for comparable coverage rises, and the resulting solution set becomes difficult to visualize and inspect \citep{FlemingPurshouseLygoe2005ManyObjectiveEngineering,AllmendingerEtAl2022IncreaseObjectives}. Objective reduction addresses this mismatch between the reported objective dimension and the smaller structure that may govern the engineering decision.

\subsection{Objective reduction methods}

Objective reduction seeks to represent a many-objective problem in fewer dimensions while retaining the information needed for optimization and decision making. The output may be a subset of representative objectives, a collection of objective groups, or an aggregation that replaces several objectives with fewer composite criteria. This task is different from choosing a preferred Pareto solution. Preference articulation selects among tradeoffs, whereas objective reduction asks whether all reported criteria contribute distinct tradeoff information in the first place. A useful reduction should therefore make explicit what it aims to preserve, such as dominance relations, the geometry of a sampled front, pairwise dependence, or conditional variation after other objectives are fixed.

One family of methods treats preservation of Pareto order as the central criterion. Dominance-based approaches identify objective subsets that retain the dominance structure of the original problem or quantify the error introduced when objectives are removed \citep{BrockhoffZitzler2006AreAllObjectives,BrockhoffZitzler2009ObjectiveReduction}. Related methods integrate objective selection into an evolutionary search, cluster objectives according to similar behavior, or construct aggregation trees that organize how criteria can be combined \citep{SaxenaEtAl2013ObjectiveReduction,GuoWangWang2013ObjectiveClustering,YuanEtAl2018ObjectiveReduction,deFreitasFlemingGuimaraes2015AggregationTrees}. These methods can reduce the search dimension and simplify the alternatives presented to a decision maker, but the meaning of the reduced problem depends on whether objectives are removed, represented by a selected member, or explicitly aggregated.

A second family infers redundancy from objective values evaluated on a sampled solution set. Principal component methods identify low-dimensional linear variation, while nonlinear dependence measures and clustering methods detect relationships that are not well represented by linear correlation alone \citep{CheungGuLiu2016ObjectiveExtraction,LiangEtAl2018MIC,ChughEtAl2023Correlations}. Visualization-oriented approaches use the resulting structure to map a many-objective solution set into fewer dimensions while attempting to preserve dominance or distributional information \citep{ZhenEtAl2020Visualising,ZhengEtAl2019TowardsManyObjective}. These approaches are valuable for post-Pareto interpretation and can reveal empirical redundancy that is difficult to infer from symbolic model expressions. Their conclusions, however, are conditional on the sampled region and its density. A global sample can average over local changes in objective relationships, while a sparse or biased sample can make objectives appear more or less dependent than they are over the relevant feasible region.

The timing of reduction is therefore important. Methods that operate on a nondominated population begin after a high-dimensional solution set has been generated, so they simplify interpretation or subsequent search but do not reduce the cost of obtaining the initial Pareto approximation. This limitation is consequential for nonlinear engineering models in which every Pareto point may require an expensive simulation, a multistart nonlinear program, or a mixed-integer solve. Pre-Pareto screening instead uses information contained in the formulation, such as objective derivatives, constraint coefficients, and active-set geometry, to identify candidate relationships before the full solution set exists. The two strategies are complementary. A formulation-aware method can propose a reduction early, and a later Pareto analysis can audit how much tradeoff information that reduction preserves.

Engineering studies have demonstrated both roles. Objective subsets have been selected in mixed-integer sustainability models. A constraint-informed linear dimensionality reduction method has also grouped economic and environmental criteria and evaluated the proposed reduction through conditional Pareto information loss \citep{GuillenGosalbez2011MILPObjectiveReduction,RussellAllman2023Sustainable}. Related work has examined changing cost and emissions relationships in demand response \citep{WangAllman2024DemandResponse}. For process design with uncertain sustainability objectives, stochastic community detection has been used to identify a grouping that remains informative across scenarios, followed by a Pareto-front audit showing little to no tradeoff-information loss for the robust grouping in the studied problem \citep{WangAllman2024UncertainObjectives}. Together, these studies establish formulation-aware objective grouping as a complement to reduction based solely on sampled objective values. The roles of local first-order approximation and graph-based partitioning are therefore reviewed together.

\subsection{Constrained nonlinear optimization}
\label{sec:constrained_nonlinear_background}

Constrained nonlinear optimization requires objective improvement to be coordinated with the satisfaction of nonlinear equations and inequalities. Objective gradients describe local changes in performance, while constraint derivatives describe restrictions on feasible movement. Equality constraints must be satisfied throughout the feasible region, whereas inequality constraints restrict local directions when they are active. A direction that improves an objective without constraints may therefore be unavailable in the constrained problem. This geometry motivates methods that combine derivative information with local approximations, projection, and feasibility correction \citep{Rosen1960GradientProjectionLinear,Rosen1961GradientProjectionNonlinear,boggs1995sequential}.

Gradient projection methods modify a search direction to account for the constraints that restrict movement. Classical constructions project objective directions onto appropriate linearized constraint surfaces, with additional corrections needed to follow curved nonlinear boundaries \citep{Rosen1960GradientProjectionLinear,Rosen1961GradientProjectionNonlinear}. A related approach projects a trial point back onto the feasible set. For closed convex sets, spectral projected gradient methods combine such projections with adaptive step lengths and nonmonotone line searches \citep{birgin2000nonmonotone}. For nonconvex constraints, inexact restoration methods combine projected gradient steps with a separate phase for improving feasibility \citep{gomes2009spectral}. These developments distinguish the local geometry used to construct a direction from the correction used to obtain an acceptable point. This distinction is relevant when projected directions guide the selection of points at which nonlinear objective relationships are evaluated.

Other nonlinear programming methods use local subproblems to coordinate objective improvement and feasibility. Sequential quadratic programming constructs a quadratic model of the Lagrangian subject to linearized constraints, then updates the model as the iterate changes \citep{boggs1995sequential}. Interior-point methods instead incorporate inequality constraints through barrier formulations and compute primal-dual steps. The implementation of filter line-search in Ipopt includes a feasibility restoration phase when progress under the regular step procedure is inadequate \citep{WachterBiegler2006Ipopt}. These methods provide practical tools for solving constrained subproblems, including the nonlinear projection problems required to return trial points to the original feasible set.

Outer approximation uses local linearization within a decomposition framework for mixed-integer nonlinear optimization. In its classical convex form, it alternates between nonlinear subproblems with fixed discrete decisions and a mixed-integer linear master problem that accumulates objective and constraint linearizations. The nonlinear subproblems provide feasible solutions and derivative information, while the master problem supplies lower bounds and selects new discrete configurations \citep{DuranGrossmann1986OuterApproximation,FletcherLeyffer1994OuterApproximation}. Engineering applications include structural topology and sizing, power-system unit commitment, and process synthesis \citep{SilihEtAl2008MechanicalStructures,PangEtAl2021UnitCommitmentOA,DuranGrossmann1986ProcessSynthesis}. For nonlinear objective reduction, the relevant inspiration is the use of first order models at multiple selected points to summarize information from nonlinear objectives and constraints.

\subsection{Community detection}
\label{sec:community_detection_background}

Community detection identifies groups of strongly related entities from a graph representation of their interactions. Nodes represent the entities, and weighted edges quantify the relationships between them. A common criterion is modularity, which compares the connections within candidate communities with those expected under a specified null model \citep{NewmanGirvan2004Community}. The Louvain algorithm seeks high-modularity partitions through repeated node moves and aggregation of communities, while the Leiden algorithm adds a refinement stage that addresses poorly connected communities \citep{BlondelEtAl2008FastUnfolding,TraagWaltmanVanEck2019Leiden}.

In engineering optimization, graph communities can reveal groups of variables or subsystems that are strongly coupled internally but interact more weakly with the remainder of a model. DeCODe uses a graph representation of optimization problems to generate decompositions for distributed solution \citep{AllmanTangDaoutidis2019DeCODe}. Related work applies community detection to the decomposition of nonlinear model predictive control problems \citep{TangEtAl2018CommunityNMPC}. Combining community detection with optimality-condition decomposition has also supported distributed control of a quadruple-tank system and the Barcelona drinking-water network \citep{SegoviaEtAl2021DistributedMPC}. These applications illustrate two distinct modeling choices: defining edge weights that represent the relevant couplings and selecting a graph partition that organizes those couplings into useful groups.

\section{Methodology}
\label{sec:method}

\subsection{Linear ORCA}
\label{sec:linear_orca}

This subsection summarizes the linear dimensionality reduction method and its pairwise correlation-strength construction \citep{RussellAllman2023Sustainable}. Consider a many-objective linear program with $M$ objectives,
\begin{align}
\min_x\quad & \left\{c_1^{\trans}x,\ldots,c_M^{\trans}x\right\},\\
\text{subject to}\quad
& Ax\leq b,\\
& Dx=e,
\label{eq:linear_maop}
\end{align}
where $x\in\R^p$, $c_i\in\R^p$ is the coefficient vector of objective $i$, and the rows of $A$ and $D$ define inequality and equality surfaces, respectively. Because the objective vectors and constraint normals are constant, the relationship between a pair of objectives can be evaluated by comparing their descent directions relative to each planar constraint surface.

For inequality row $a_k^{\trans}x\leq b_k$, the vector $a_k$ is normal to the surface and $-c_i$ is a descent direction for objective $i$. Decomposing this direction into normal and tangent components gives
\begin{align}
c_{ik}^{N}
&=\frac{(-c_i)^{\trans}a_k}{a_k^{\trans}a_k}a_k,\\
c_{ik}^{P}
&=-c_i-c_{ik}^{N}.
\label{eq:linear_projection}
\end{align}
For any vector $v$, let $\widehat v=v/\norm{v}_2$ when $v\neq0$ and $\widehat v=0$ when $v=0$. Normalization prevents objective units and gradient magnitudes from dominating the comparison. The signed interaction between objectives $i$ and $j$ along surface $k$ is the cosine of their normalized tangent directions,
\begin{equation}
S_{ijk}=(\widehat c_{ik}^{P})^{\trans}\widehat c_{jk}^{P},
\qquad -1\leq S_{ijk}\leq1.
\label{eq:linear_strength}
\end{equation}
A positive value indicates that the two objectives favor aligned motion along the surface, a negative value indicates opposing motion, and a value near zero indicates local orthogonality.

Not every inequality surface is equally informative for every objective pair. If both descent directions point into the feasible half-space, that surface does not restrict either objective locally and receives zero weight. Every other inequality interaction receives
\begin{equation}
W_{ijk}=1-\frac{\alpha_w}{1+\exp(-\beta_w S_{ijk})}.
\label{eq:weight}
\end{equation}
The weighting assigns greater influence to competing interactions because a single restrictive surface can create an important tradeoff even when the objectives align on other surfaces. The reported calculations use $\alpha_w=0.9$ and $\beta_w=100$. These hyperparameters control the size of the weight adjustment and the steepness of its transition, respectively, and can be tuned for different problems. Equality constraints restrict motion in both normal directions, so both objective directions are projected onto each equality surface and the resulting interaction receives unit weight.

The surface-specific interactions are combined into an objective correlation strength on $[0,1]$,
\begin{equation}
A_{ij}=\frac{1}{2}\left(
1+\frac{\sum_k W_{ijk}S_{ijk}}{\sum_k W_{ijk}}
\right).
\label{eq:linear_correlation_strength}
\end{equation}
This transformation maps perfect competition to zero, a neutral interaction to $0.5$, and perfect alignment to one. We refer to $A_{ij}$ as the ORCA correlation strength. It is a constraint-conditioned graph edge score rather than a statistical correlation coefficient. If every surface receives zero weight, the pair is assigned the neutral value $A_{ij}=0.5$, and diagonal entries are set to one. The matrix $A$ defines a weighted graph with one node per objective. A clustering or community-detection method then partitions this graph into a supplied number $G$ of objective groups.

\subsection{Local linearization for assessing nonlinear objective interactions}
\label{sec:local_interactions}

ORCA considers the smooth nonlinear many-objective problem
\begin{align}
\min_x\quad & \bm f(x)=\left(f_1(x),\ldots,f_M(x)\right),\\
\text{subject to}\quad
& g_k(x)\leq0, && k=1,\ldots,K_g,\\
& h_q(x)=0, && q=1,\ldots,K_h,\\
& x\in\mathcal B,
\label{eq:nonlinear_problem}
\end{align}
where $\mathcal B$ denotes the variable bounds, which may also be represented as inequalities. Let $x_n$ be a selected feasible point at which the required objective and constraint derivatives exist. The first-order models around $x_n$ are
\begin{align}
f_i(x)&\approx f_i(x_n)+\nabla f_i(x_n)^{\trans}(x-x_n),\\
g_k(x)&\approx g_k(x_n)+\nabla g_k(x_n)^{\trans}(x-x_n),\\
h_q(x)&\approx h_q(x_n)+\nabla h_q(x_n)^{\trans}(x-x_n).
\label{eq:local_linearization}
\end{align}
These local models provide the objective-gradient directions and linearized constraint surfaces used to calculate objective correlation strength. New sampling points are repaired against the original nonlinear feasible set rather than the linearized constraints.

At $x_n$, for an inequality constraint $g_k(x)\leq 0$ with
$\nabla g_k(x_n)\neq 0$, the component of the descent direction
$-\nabla f_i(x_n)$ tangent to the linearized constraint surface is:
\begin{equation}
t_{ik}^n=(-\nabla f_i(x_n))-
\frac{\nabla g_k(x_n)^{\trans}(-\nabla f_i(x_n))}{\norm{\nabla g_k(x_n)}_2^2}\,\nabla g_k(x_n).
\label{eq:tangent_projection}
\end{equation}
To score a pair of objectives, ORCA projects a descent direction only when it points toward the infeasible side of the linearized inequality \citep{WangAllman2025NonlinearORCA}. Using the normalization convention of Section~\ref{sec:linear_orca}, the feasible projected gradient $d_{ik}^n$ is defined as follows:
\[
d_{ik}^{n}=
\begin{cases}
\widehat{t_{ik}^n}, & \nabla g_k(x_n)^{\trans}(-\nabla f_i(x_n))>0,\\
\widehat{-\nabla f_i(x^n)}, & \nabla g_k(x_n)^{\trans}(-\nabla f_i(x_n))\leq0.
\end{cases}
\]
An inward direction can lead toward an interior optimum in a nonlinear problem. Projecting it onto the boundary would discard this component of descent. For an equality, movement perpendicular to the surface is restricted in either direction, so all descent directions are projected onto its tangent and normalized, using Eq.~\eqref{eq:tangent_projection}.

For objectives $i$ and $j$, the interaction along surface $k$ linearized at $x_n$ is
\begin{equation}
S_{ijkn}=(d_{ik}^{n})^{\trans}d_{jk}^{n}.
\label{eq:local_interaction}
\end{equation}
Positive values indicate aligned local directions, negative values indicate opposing directions, and values near zero indicate local orthogonality when both directions are nonzero. By the normalization convention, a zero direction contributes zero to an off-diagonal interaction.

\subsection{Feasible point generation}
\label{sec:point_generation}

Linearization at a single point is insufficient for assessing objective interaction in nonlinear many-objective problems because objective gradients and constraint normals change with location. As such, we propose a method for intelligently sampling different fixed points using a projected-gradient strategy. At a current point $x_n$ with the number of $K = K_g + K_h$ constraints, a random step direction is formed as a conic combination of the gradients of all objective vectors
\begin{equation}
\Delta^n=
\frac{\sum_{i=1}^{M}\omega_i\sum_{k=1}^{K}d_{ik}^{n}}
{K\sum_{i=1}^{M}\omega_i},
\qquad \omega_i\sim\mathcal U(0,1),
\label{eq:conic_direction}
\end{equation}
By sampling within the cone spanned by projected objective gradients, the search moves in a direction that improves at least some of the objective values, ensuring sampling of regions more likely to be active in determining the Pareto frontier. The step of length $\eta$ is a tunable hyperparameter for our algorithm, analogous to learning rate in gradient descent. A finite trial step $x_n+\eta\Delta^n$ can leave the nonlinear feasible region. The next selected point is therefore obtained by projecting the trial point back to the feasible set,
\begin{equation}
x_{n+1}=\arg\min_{x\in\X}
\norm{x-\left(x_n+\eta\Delta^n\right)}_2^2,
\label{eq:feasibility_projection}
\end{equation}

where $\X$ is the original nonlinear feasible set. The procedure is repeated from each feasible seed. Seeds are initial feasible point for linearization, and they are  obtained by using single objective optimals. Let $\mathcal S$ denote the set of retained seeds and generated feasible points. ORCA evaluates the local interactions in Eq.~\eqref{eq:local_interaction} at these points.

\subsection{Correlation strength aggregation and objective grouping}
\label{sec:aggregation_partitioning}

Let $\mathcal K_n$ contain the constraint surfaces included in the interaction calculation. For each point $x_n\in\mathcal S$, ORCA evaluates $S_{ijkn}$ for each pair of objectives and each constraint $k\in\mathcal K_n$. Weights are determined in the same as linear case, except that inward-pointing gradients are not assigned zero weight since optimal solutions may lie on the interior of feasible space for nonlinear objectives. An included inequality receives the weight in Eq.~\eqref{eq:weight} evaluated at $S_{ijkn}$, even when both descent directions point inward. The aggregated correlation strength is:
\begin{equation}
A_{ij}=\frac{1}{2}\left(
1+\frac{\sum_{n}\sum_{k\in\mathcal K_n}W_{ijk n}S_{ijkn}}
{\sum_{n}\sum_{k\in\mathcal K_n}W_{ijkn}}
\right).
\label{eq:aggregate}
\end{equation}
A value greater than 0.5 indicates net alignment, a value below 0.5 indicates net competition, and 0.5 is neutral. If the denominator is zero, the neutral value is assigned. The pairwise values $A_{ij}$ form the adjacency matrix $A$ of a weighted objective graph. Average-linkage clustering returns a partition $\Pi$ with the supplied number $G$ of groups. With Leiden community detection, the resolution is varied to seek $G$ groups. ORCA returns both the adjacency matrix and the objective partition. How each group is represented in a reduced optimization model is a separate modeling choice that is beyond the scope of this work.

Algorithm~\ref{alg:nonlinear_orca} summarizes the workflow, whose computational cost spans three stages: feasible-point generation, correlation-graph construction, and graph partitioning. Derivatives are available across the $N=\lvert\mathcal S\rvert$ sampled points, constructing projections and computing all pairwise interactions costs $\mathcal O(N\bar K_a M^2p)$ arithmetic operations, where $\bar K_a=N^{-1}\sum_n\lvert\mathcal K_n\rvert$ is the mean number of constraints evaluated per point and $p$ is the number of decision variables. Storing the resulting dense objective graph requires $\mathcal O(M^2)$ memory. Finally, although exact modularity maximization is NP-hard \citep{BrandesDellingEtAl2008Modularity}, heuristic community-detection methods such as Leiden avoid this intractability \citep{BlondelEtAl2008FastUnfolding,TraagWaltmanVanEck2019Leiden}. Each scan over the edges of the dense objective graph costs $\mathcal O(M^2)$, so the total grouping time depends on the number of graph passes and resolutions tested.
\begin{algorithm}[htbp]
\caption{Objective Reduction Community Algorithm for nonlinear problems}
\label{alg:nonlinear_orca}
\DontPrintSemicolon
\KwIn{Objectives $\bm f$, constraints $g$ and $h$, feasible initial points, points per trajectory $R$, step length $\eta$, target group count $G$}
\KwOut{Adjacency matrix $A$ and objective partition $\Pi$}
$\mathcal S\leftarrow$ the set of feasible initial points\;
\ForEach{feasible initial point $x_0$}{
  \For{$n\leftarrow0$ \KwTo $R-1$}{
    Form the sampling directions $d_{ik}^n$\;
    Construct $\Delta^n$ with Eq.~\eqref{eq:conic_direction}\;
    Project $x_n+\eta\Delta^n$ onto $\X$ with Eq.~\eqref{eq:feasibility_projection} to obtain $x_{n+1}$\;
    $\mathcal S\leftarrow\mathcal S\cup\{x_{n+1}\}$\;
  }
}
\ForEach{$x_n\in\mathcal S$ and constraint surface $k\in\mathcal K_n$}{
  Linearize the objectives and constraints at $x_n$\;
  Compute $d_{ik}^{n}$ and the pairwise interactions $S_{ijkn}$ with Eq.~\eqref{eq:local_interaction}\;
}
Aggregate all interactions into the adjacency matrix $A$ with Eq.~\eqref{eq:aggregate}\;
Partition the graph defined by $A$ to obtain $\Pi$ with target group count $G$\;
\textbf{return} $A,\Pi$\;
\end{algorithm}

\section{Case studies and discussion}
\label{sec:study}

\subsection{Illustrative example}
\label{sec:toy}

 We first consider four objectives over an elliptical feasible region in two decision variables, defined by
\begin{equation}
g(x)=\left(\frac{x_1}{1.35}\right)^2+
\left(\frac{x_2}{0.82}\right)^2-1\leq0,
\label{eq:toy_constraint}
\end{equation}
with
\begin{align}
f_1(x)&=-x_1,\\
f_2(x)&=-0.94x_1-0.10x_2+0.05x_2^2,\\
f_3(x)&=x_1,\\
f_4(x)&=-x_2+0.18x_1^2.
\label{eq:toy_objectives}
\end{align}
The first two objectives favor movement toward the right side of the ellipse. The third favors the opposite side, and the fourth primarily favors the upper boundary. This geometry defines the expected groups $\{f_1,f_2\}$, $\{f_3\}$, and $\{f_4\}$.

\begin{figure}[htbp]
\centering
\includegraphics[width=\linewidth]{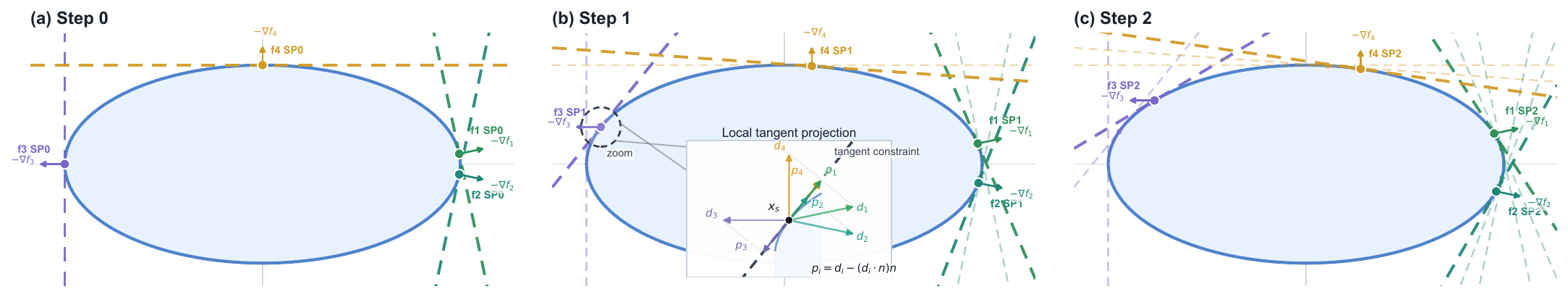}
\caption{Selected point generation on a two dimensional ellipse. Panel (a) shows the four single-objective optima. Panels (b) and (c) show three projected gradient iterations for generating new fixed points starting at the four single-objective optimal solution points. Dashed lines denote local tangent approximations. The full numerical calculation approximates the ellipse defined by Eq.~\eqref{eq:toy_constraint} using local linearizations at 68 selected points.}
\label{fig:selected_points}
\end{figure}

Figure~\ref{fig:selected_points} illustrates the projected gradient descent approach utilized to generate new fixed points. Each trajectory starts from a single-objective optimum. At the current point, Algorithm~\ref{alg:nonlinear_orca} constructs objective-related tangent directions, samples a conic combination, and takes a finite trial step. The feasibility projection then returns the trial point to the nonlinear feasible set. Repeating this process from the four seeds produces selected points in regions approached from different objective-improvement directions.

\begin{figure}[htbp]
\centering
\includegraphics[width=1.8in]{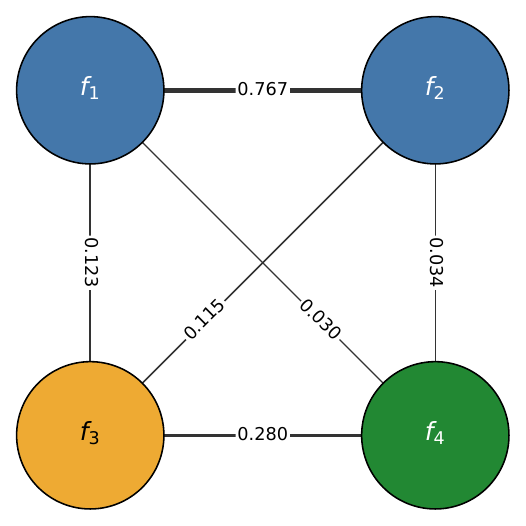}
\caption{Correlation graph of the ellipse problem.}
\label{fig:Ill_obj_graph}
\end{figure}

Starting from the four single-objective optima, the calculation produced 68 selected points. The objective gradients and local constraint normal at these points determine the edge weights in the objective correlation graph shown in Figure~\ref{fig:Ill_obj_graph}.

The strongest edge connects $f_1$ and $f_2$ with correlation strength 0.767. Their correlation to other objectives are weaker, consistent with the opposing improvement directions.Using community detection with a requirement to find three communities, ORCA recovers the expected partition. It groups $f_1$ with $f_2$ and assigns $f_3$ and $f_4$ to separate singleton groups.

\subsection{DTLZ5 and DTLZ6 benchmarks}
\label{sec:dtlz56}

DTLZ5 and DTLZ6 provide controlled many-objective benchmarks with a known lower-dimensional objective structure \citep{DebThieleLaumannsZitzler2002DTLZ,DebSaxena2005Dimensionality}. We use the generalized DTLZ5$(I,M)$ and DTLZ6$(I,M)$ constructions, in which $I$ controls the intrinsic Pareto-front dimension and $M$ denotes the number of objectives. Let $n=M+k-1$, $x\in[0,1]^n$, and
\begin{align}
f_1(x)&=(1+g)\prod_{r=1}^{M-1}\cos\theta_r,\\
f_m(x)&=(1+g)
\left(\prod_{r=1}^{M-m}\cos\theta_r\right)
\sin\theta_{M-m+1},
&&m=2,\ldots,M-1,\\
f_M(x)&=(1+g)\sin\theta_1.
\label{eq:dtlz_objectives}
\end{align}
The angles are
\begin{equation}
\theta_r=
\begin{cases}
\pi x_r/2, & r<I,\\
\pi(1+2gx_r)/\{4(1+g)\}, & r\geq I.
\end{cases}
\label{eq:dtlz_angles}
\end{equation}
In DTLZ5$(I,M)$, the distance function is a convex quadratic,
\begin{equation}
g_5(x)=\sum_{r=M}^{M+k-1}(x_r-0.5)^2,
\label{eq:dtlz5_g}
\end{equation}
whereas DTLZ6$(I,M)$ uses a concave distance function whose sublinear terms have the same form as capital-cost models with economies of scale,
\begin{equation}
g_6(x)=\sum_{r=M}^{M+k-1}x_r^{0.1}.
\label{eq:dtlz6_g}
\end{equation}
For both problems, the prescribed partition consists of one aligned block $\{f_1,\ldots,f_{M-I+1}\}$ and $I-1$ singleton objectives. Their degenerate Pareto fronts have a known intrinsic dimension and objective structure \citep{IshibuchiEtAl2016DegenerateFronts}, which makes these problems suitable controlled tests of structural recovery.

\begin{figure}[htbp]
\centering
\includegraphics[width=\linewidth]{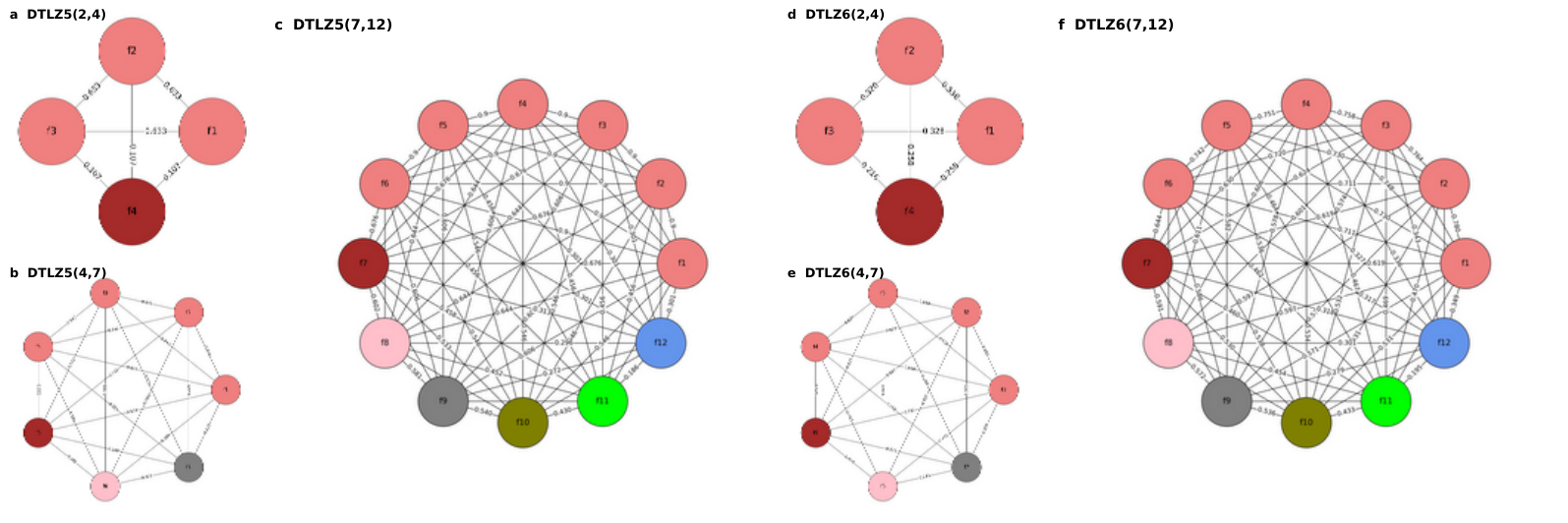}
\caption{Representative fixed-$G$ objective correlation networks. Panels (a), (b), and (c) show DTLZ5, while panels (d), (e), and (f) show DTLZ6 for $(I,M)=(2,4),(4,7),(7,12)$. Node color denotes the average-linkage partition, and edge width encodes ORCA correlation strength on $[0,1]$. Every displayed case recovered the prescribed partition in five of five seeds with ARI equal to one.}
\label{fig:dtlz_networks}
\end{figure}

Agreement with the prescribed partition is measured by the adjusted Rand index (ARI), which equals one for an exact match \citep{hubert1985comparing}. The structural-recovery protocol used $k=10$, analytic gradients, deterministic feasible near-extreme seeds, one generated point per seed, $\eta=0.03$, $\tau=10^{-8}$, and $G=I$. Random seeds 0 through 4 controlled conic-direction sampling. For DTLZ6, the derivative of $x^{0.1}$ was evaluated at $\max(x,10^{-12})$ to avoid the boundary singularity. All ten settings, five from each family, recovered the prescribed partition for every seed. Figure~\ref{fig:dtlz_networks} shows six representative networks spanning $(I,M)=(2,4),(4,7),(7,12)$ in both families. Their off-diagonal correlation strengths range from 0.108 to 0.900 for DTLZ5 and from 0.195 to 0.781 for DTLZ6. Node colors are determined by the recovered partition rather than imposed from the prescribed labels.

A separate high-dimensional audit considered three settings for each family,
\[
(I,M,k)\in\{(5,16,10),(5,20,100),(5,20,500)\}.
\]
Each run used deterministic feasible near-extreme seeds and one generated point per seed, leaving 31 to 40 distinct points after duplicate filtering. The prescribed grouping was recovered in all 30 runs. Thus, within the tested settings, structural recovery is maintained as both the objective count and the number of distance variables increase.

\begin{table}[htbp]
\caption{Fixed-$G$ structural recovery in the DTLZ audits. Each high-dimensional row contains five seeds.}
\label{tab:dtlz_recovery}
\centering
\small
\begin{tabular}{llrr}
\toprule
Family & $(I,M,k)$ & Exact runs & Mean ARI\\
\midrule
DTLZ5 & $(5,16,10)$ & 5/5 & 1.000\\
DTLZ6 & $(5,16,10)$ & 5/5 & 1.000\\
DTLZ5 & $(5,20,100)$ & 5/5 & 1.000\\
DTLZ6 & $(5,20,100)$ & 5/5 & 1.000\\
DTLZ5 & $(5,20,500)$ & 5/5 & 1.000\\
DTLZ6 & $(5,20,500)$ & 5/5 & 1.000\\
\bottomrule
\end{tabular}
\end{table}

These results establish recovery of the known block-and-singleton structure for the reported DTLZ5 and DTLZ6 settings. The evidence remains conditional on the supplied group count $G$. The experiments do not evaluate automatic selection of the number of groups, which is a separate model-selection problem.

The step length and number of selected points jointly determine how much of the relevant nonlinear geometry is sampled. An earlier DTLZ5 sensitivity experiment examined these choices using single-objective optima as starting points \citep{WangAllman2025NonlinearORCA}. Its initial step-length study used 40 selected points per initial objective seed and 20 repetitions for each setting. Reducing an excessively large step generally improved recovery, but the smallest steps did not uniformly achieve the highest accuracy when the number of points was held fixed.

\begin{figure}[htbp]
\centering
\includegraphics[width=\linewidth]{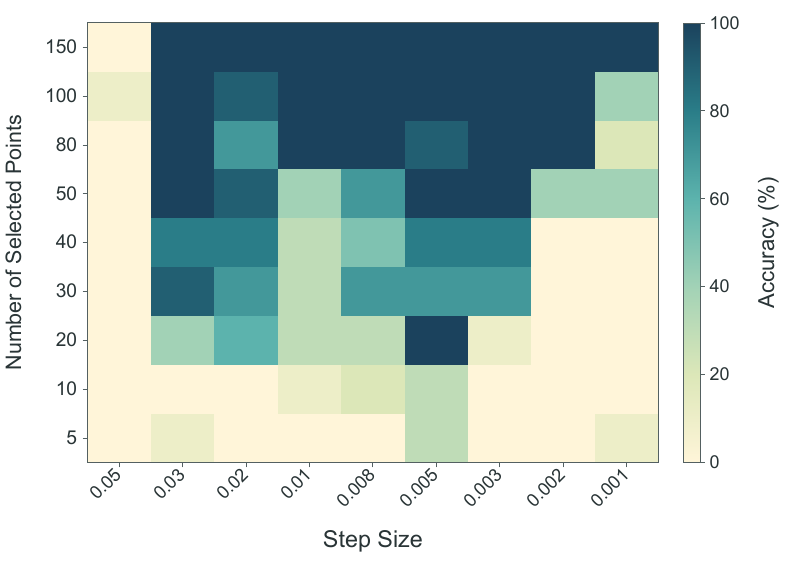}
\caption{Heat map for grouping accuracy of DTLZ5(5,20) sensitivity test results. Each grid
in the graph is calculated 10 times with corresponding step size parameters and number of
selected points for each starting point.}
\label{fig:dtlz_sampling_sensitivity}
\end{figure}

Figure~\ref{fig:dtlz_sampling_sensitivity} shows the joint sensitivity to step size and sampling effort for DTLZ5$(5,20)$. With five additional points per initial point, exact recovery ranged from 0\% to 30\% across the nine step sizes. With 150 additional points, all ten repetitions recovered the prescribed groups at each tested step size from 0.03 to 0.001, while none recovered them at 0.05.

DTLZ5$(5,16)$ was then used to evaluate downstream many-objective optimization with the nondominated sorting genetic algorithm III (NSGA-III) \citep{jain2013evolutionary}. Its prescribed partition is
\[
\{f_1,\ldots,f_{12}\},\{f_{13}\},\{f_{14}\},\{f_{15}\},\{f_{16}\}.
\]
ORCA recovered this partition in all five runs, with ARI equal to one. The aligned block was replaced by its arithmetic mean and the four singleton objectives were retained, reducing the NSGA-III problem from 16 objectives to five. The comparison used the original 16-objective space for performance evaluation. Approximate hypervolume (HV) was estimated with 50{,}000 Monte Carlo samples, and empirical inverted generational distance IGD was computed against the pooled nondominated archive formed from the compared formulations for each optimizer seed.

The reduced formulation was evaluated under two budgets. The natural budget used the reference-direction population associated with five objectives and required 3{,}500 evaluations, compared with 13{,}600 for the full 16-objective formulation. The equal-evaluation run increased the reduced search to 13{,}615 evaluations. Total time includes an average ORCA preprocessing cost of 0.982~s for both reduced formulations. Table~\ref{tab:dtlz5_downstream} summarizes the paired results.

\begin{table}[htbp]
\caption{Paired DTLZ5$(5,16)$ downstream results. Values are mean $\pm$ sample standard deviation across five optimizer seeds. Total time includes ORCA preprocessing for the reduced formulations.}
\label{tab:dtlz5_downstream}
\centering
\footnotesize
\setlength{\tabcolsep}{3.2pt}
\begin{tabular}{lrrrrr}
\toprule
Method & Obj. & Evals. & Time (s) & Approx. HV & Empirical IGD\\
\midrule
Full & 16 & 13{,}600 & $14.84\pm2.00$ & $2.640\pm0.266$ & $0.410\pm0.047$\\
Reduced (natural) & 5 & 3{,}500 & $4.95\pm0.74$ & $3.689\pm0.296$ & $0.174\pm0.012$\\
Reduced (equal evals.) & 5 & 13{,}615 & $16.18\pm2.09$ & $3.891\pm0.198$ & $0.166\pm0.009$\\
\bottomrule
\end{tabular}
\end{table}

Under the natural budget, objective reduction decreases the evaluation count by 74.3\% and total time by 66.6\%, corresponding to an approximately threefold speedup. Approximate hypervolume increases by 39.7\% and empirical IGD decreases by 57.7\%. All five optimizer seeds show higher hypervolume, lower empirical IGD, and lower total time. At nearly equal evaluation counts, approximate hypervolume increases by 47.4\% and empirical IGD decreases by 59.5\%, again with improvement for all five seeds. Total time is 9.0\% higher in this comparison because the longer reduced search and ORCA preprocessing remove the runtime advantage. These two budgets separate the benefit of reducing the many-objective search dimension from the benefit of using fewer reference directions and evaluations.

A supporting DTLZ5$(5,12)$ experiment is reported in Appendix~\ref{sec:si_dtlz}. ORCA reduces the 12 objectives to five using the prescribed mean aggregation, and all 20 optimizer seeds show higher approximate hypervolume, lower empirical IGD, and shorter NSGA-III time under the natural reference-direction budgets.

\subsection{DTLZ9 benchmark}
\label{sec:dtlz9}

DTLZ9 provides a controlled case in which the objective gradients alone contain no pairwise grouping information, while the nonlinear constraints distinguish the prescribed groups. Let $B_1,\ldots,B_M$ be disjoint sets that partition the decision-variable indices $\{1,\ldots,n\}$. The objective for each block and the constraints coupling the blocks are
\begin{align}
f_j(x)&=\sum_{r\in B_j}x_r^{0.1},
&&j=1,\ldots,M,\\
g_j(x)&=1-f_j(x)^2-f_M(x)^2\leq0,
&&j=1,\ldots,M-1.
\label{eq:dtlz9}
\end{align}
On the Pareto set,
\begin{equation}
f_1=\cdots=f_{M-1}=\cos\theta,
\qquad
f_M=\sin\theta,
\label{eq:dtlz9_pf}
\end{equation}
so the prescribed partition is $\{f_1,\ldots,f_{M-1}\}$ and $\{f_M\}$. Because the objectives depend on disjoint variable blocks, every raw off-diagonal gradient cosine is zero. A comparison based only on the objective gradients therefore assigns the same neutral relationship to every pair and provides no information for distinguishing the two groups.

\begin{figure}[htbp]
\centering
\includegraphics[width=0.96\linewidth]{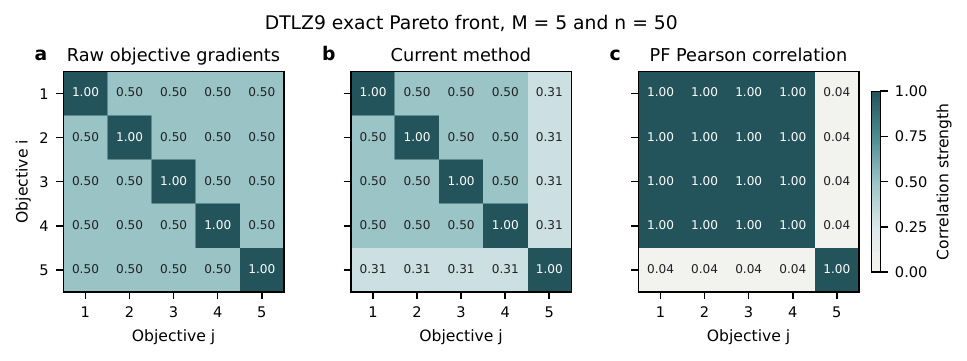}
\caption{DTLZ9$(M=5,n=50)$ objective relationships. Panel (a) shows the adjacency obtained from raw objective-gradient cosine, which is neutral for every pair. Panel (b) shows the ORCA correlation-strength matrix. The lower cross-group values separate $f_5$ from $f_1$ through $f_4$ and recover the prescribed two-group partition. Panel (c) shows Pearson association of objective values on the analytic Pareto set, rescaled to $[0,1]$ for comparison.}
\label{fig:dtlz9_matrices}
\end{figure}

Figure~\ref{fig:dtlz9_matrices} reports objective relationships in the case where $M=5$ objectives and $n=50$ decision variables. Raw gradient cosine produces an adjacency matrix with 0.5 for every off-diagonal entry. ORCA incorporates the nonlinear constraints and obtains correlation strengths of approximately 0.31 between $f_5$ and each of $f_1$ through $f_4$, while the relationships among $f_1$ through $f_4$ remain at 0.5. The within-block edges are therefore consistently stronger than the cross-block edges. Average-linkage clustering with $G=2$ recovers the prescribed partition $\{f_1,f_2,f_3,f_4\}\mid\{f_5\}$ from this matrix. In contrast, any partition obtained from the raw-gradient matrix would be determined only by tie breaking because all objective pairs have identical edge weights.

\begin{figure}[htbp]
\centering
\includegraphics[width=0.92\linewidth]{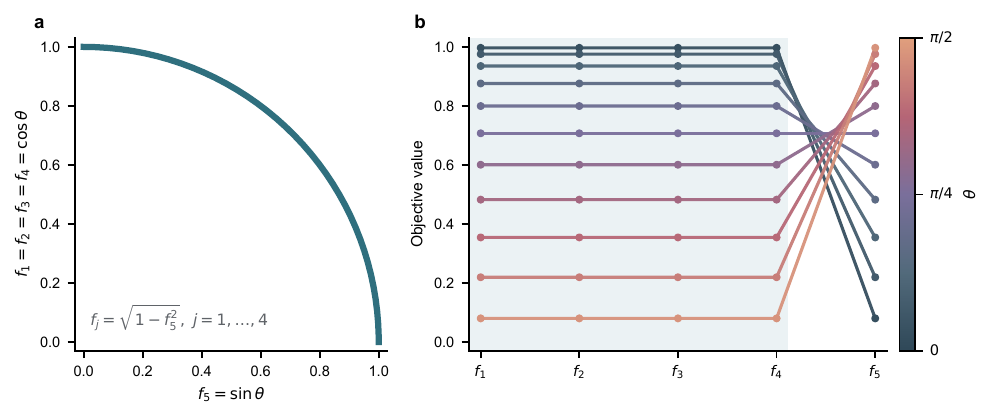}
\caption{Analytic DTLZ9 Pareto structure. Panel (a) shows $f_1=\cdots=f_{M-1}=\cos\theta$ and $f_M=\sin\theta$. Panel (b) presents the same relationship in parallel coordinates. This known structure defines the reference partition used to evaluate the pre-Pareto grouping methods.}
\label{fig:dtlz9_geometry}
\end{figure}

The solution-set-based Pearson analysis in Fig.~\ref{fig:dtlz9_matrices}(c) also recovers the structure, with perfect positive association among $f_1$ through $f_4$ and strong negative association with $f_5$. However, it requires objective values sampled from the Pareto set. Figure~\ref{fig:dtlz9_geometry} shows the analytic Pareto structure used as the external reference: the first $M-1$ objectives coincide as $\cos\theta$, while the final objective follows $\sin\theta$. Among the comparison methods used here, ORCA is therefore the only method that identifies the prescribed DTLZ9 grouping before a Pareto solution set is generated. Raw gradient cosine cannot distinguish the groups, whereas the objective-value method obtains the grouping only after the Pareto set is supplied.

\subsection{CCUS network}
\label{sec:ccus}

The engineering application is a continuous nonlinear carbon capture, utilization, and storage network with four emission sources and six candidate sinks: algae, greenhouse use, saline storage, methanol, urea, and acetic acid. Related formulations combine source and sink allocation, treatment, transport, cost, and life-cycle emissions \citep{RohEtAl2019CCUPaths,LeonzioFoscoloZondervan2019CO2SupplyChain}. The model contains 82 scaled continuous variables and minimizes total annualized cost (TAC), total emissions, and an inherent safety index (ISI). The same network and objective definitions are evaluated under two parameter conditions. Table~\ref{tab:ccus_sink_parameters} summarizes the sink-level coefficients that most directly explain the change in objective grouping. Appendix~\ref{sec:si_model} gives the model constraints and objectives. Appendix~\ref{sec:si_conditions} gives the parameters for both conditions. The model implementation is included in the accompanying data and code archive.

The three objectives are coupled through the source balances, treatment decisions, transport requirements, and sink allocation. Total emissions include uncaptured source emissions, treatment emissions, transport-energy emissions, and carbon loss at the sinks. The safety index penalizes total transport and treatment activity and adds a sink-specific penalty for the flow sent to each destination. Total annualized cost combines treatment and transport costs with nonlinear equipment and pipeline costs and sink processing charges or credits. Because the objectives depend on the same flows but apply different coefficients, the parameter condition determines which objectives respond most similarly over the feasible region.

The nonlinear terms occur in the compressor capital cost and the pipeline diameter-dependent cost. Let $Q_{sk}=T_{sk}+U_{sk}$ denote treated plus direct-use flow on route $(s,k)$, and let $Q_k=\sum_s Q_{sk}$ denote total delivery to sink $k$. Compressor capital cost contains terms of the form $[(w^c_{sk}Q_{sk}/224)^2+\delta^2]^{0.42}$, where $w^c_{sk}$ is a fixed compressor coefficient. Pipeline cost is affine in the calculated diameter $D_{sk}=[(\chi_{sk}Q_k)^2+\delta^2]^{1/4}$, where $\chi_{sk}$ collects fixed temperature, pressure, velocity, and molecular-mass parameters. Away from the smoothing region, these terms vary approximately as $Q_{sk}^{0.84}$ and $Q_k^{1/2}$. With the parameters fixed within each condition, the remaining cost terms, emissions, ISI, and the network constraints are affine in the flow variables. This case therefore evaluates nonlinear objective reduction with a flow-dependent economic gradient over a linearly constrained network.

\begin{table}[htbp]
\caption{Sink-level parameters most relevant to the grouping interpretation. Here, $\mu_k$ is effective carbon loss, $r_k^{\mathrm{sink}}$ is the sink safety coefficient, and $c_k^{\mathrm{sink}}$ is the sink processing cost.}
\label{tab:ccus_sink_parameters}
\centering
\small
\setlength{\tabcolsep}{5pt}
\begin{tabular}{llrrr}
\toprule
Sink & Cond. & $\mu_k$ & $r_k^{\mathrm{sink}}$ & $c_k^{\mathrm{sink}}$\\
\midrule
Algae & 1 & 0.22 & 7 & $-7.00$\\
Algae & 2 & 0.30 & 2 & 32.79\\
Greenhouse & 1 & 0.16 & 3 & $-5.00$\\
Greenhouse & 2 & 0.45 & 1 & 49.18\\
Saline storage & 1 & 0.00 & 18 & 9.00\\
Saline storage & 2 & 0.02 & 60 & 2.19\\
Methanol & 1 & 0.18 & 32 & $-20.00$\\
Methanol & 2 & 0.30 & 2 & 32.79\\
Urea & 1 & 0.12 & 25 & $-17.00$\\
Urea & 2 & 0.00 & 60 & 0.00\\
Acetic acid & 1 & 0.30 & 30 & $-26.00$\\
Acetic acid & 2 & 0.40 & 1 & 43.72\\
\bottomrule
\end{tabular}
\end{table}

The proposed groups are evaluated independently using conditional information loss \citep{RussellAllman2023Sustainable}. Let $C$ contain the two grouped objectives and let $R$ denote the objective retained separately. Each objective is normalized as $\bar f_i=(f_i-l_i)/(u_i-l_i)$, where $l_i$ and $u_i$ are its minimum and maximum over the full three-objective Pareto approximation for the corresponding condition. At each of $P$ attained values of the retained objective, $J_p$ denotes the conditional nondominated solution set obtained while holding that objective at the selected level. The mean conditional loss is
\begin{equation}
B(C\mid R)=\frac{1}{P}\sum_{p=1}^{P}\sum_{i\in C}
\left[\max_{x\in J_p}\bar f_i(x)-\min_{x\in J_p}\bar f_i(x)\right].
\label{eq:ccus_conditional_loss}
\end{equation}
This quantity measures the remaining range of tradeoffs within the grouped objectives when the retained objective is fixed. A smaller value means that combining the pair suppresses less conditional tradeoff variation. It is obtained from the conditional Pareto calculations.

Table~\ref{tab:ccus_pair_diagnostics} summarizes the ORCA correlation strengths and the independent conditional information-loss results for both conditions. The selected pair in each condition has both the largest correlation strength and the smallest information loss.

\begin{table}[htbp]
\caption{ORCA correlation strength and mean conditional information loss for the two CCUS conditions. The selected pair in each condition is shown in bold.}
\label{tab:ccus_pair_diagnostics}
\centering
\small
\setlength{\tabcolsep}{4pt}
\begin{tabular}{llrr}
\toprule
Condition & Grouped objectives & Correlation strength & Conditional loss\\
\midrule
1 & \textbf{Emissions and ISI} & \textbf{0.8831} & \textbf{0.2900}\\
1 & TAC and emissions & 0.7781 & 0.3453\\
1 & TAC and ISI & 0.7557 & 0.7429\\
\midrule
2 & \textbf{TAC and emissions} & \textbf{0.7513} & \textbf{0.2868}\\
2 & TAC and ISI & 0.6678 & 0.3098\\
2 & Emissions and ISI & 0.5944 & 0.8609\\
\bottomrule
\end{tabular}
\end{table}

Under Condition~1, total emissions and ISI form the strongest pair. The source and sink balances propagate a change in source throughput through the treated, direct-use, vent, and sink flows. Treatment activity therefore increases emissions through the treatment emission factor of 0.0338 and simultaneously increases ISI through the treatment safety coefficient of 19. Increased network throughput likewise raises transport-energy emissions and the transport contribution to ISI, whose coefficient is 12. At the sink level, methanol, urea, and acetic acid combine nonzero carbon loss with relatively large safety coefficients, as shown in Table~\ref{tab:ccus_sink_parameters}. Reducing treatment, transport, and use of these routes therefore tends to improve emissions and ISI together.

\begin{figure}[htbp]
\centering
\includegraphics[width=\linewidth]{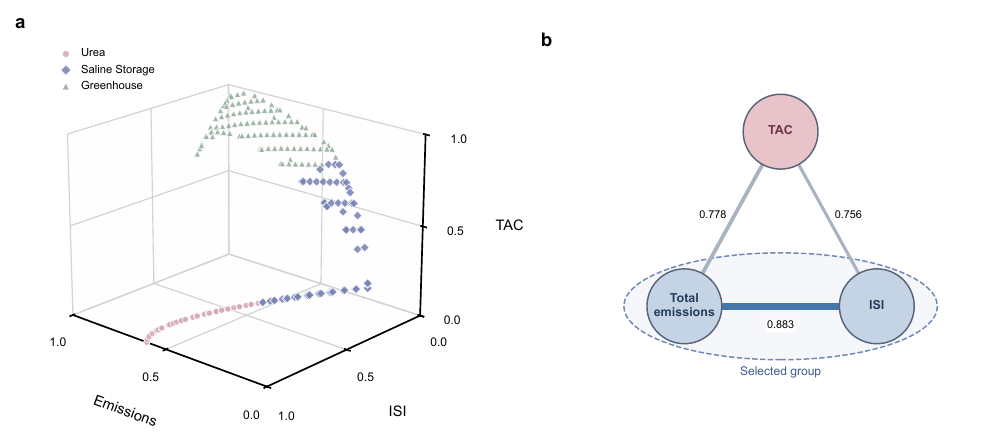}
\caption{Condition~1 CCUS Pareto approximation and ORCA objective graph. Panel (a) shows the normalized emissions, ISI, and TAC coordinates, with marker type denoting the dominant sink branch. Panel (b) shows the ORCA correlation strengths. The dashed enclosure denotes the detected group $\{\mathrm{emissions},\mathrm{ISI}\}\mid\{\mathrm{TAC}\}$.}
\label{fig:ccus_pareto_graph}
\end{figure}

The sink parameters also explain why the relationship is strong rather than perfect. Greenhouse use has the lowest safety coefficient in Condition~1 but nonzero carbon loss, whereas saline storage has zero carbon loss but a larger safety coefficient. These routes create distinct low-ISI and low-emissions branches. TAC follows a different ordering because several utilization routes receive processing credits. Urea also has the shortest transport distance and the smallest compressor coefficient among the major branches, which supports the low-cost urea solutions. The resulting Pareto approximation separates into a urea branch toward low TAC, a saline-storage branch toward low emissions, and a greenhouse branch toward low ISI, as shown in Fig.~\ref{fig:ccus_pareto_graph}.

\begin{figure}[htbp]
\centering
\includegraphics[width=0.98\linewidth]{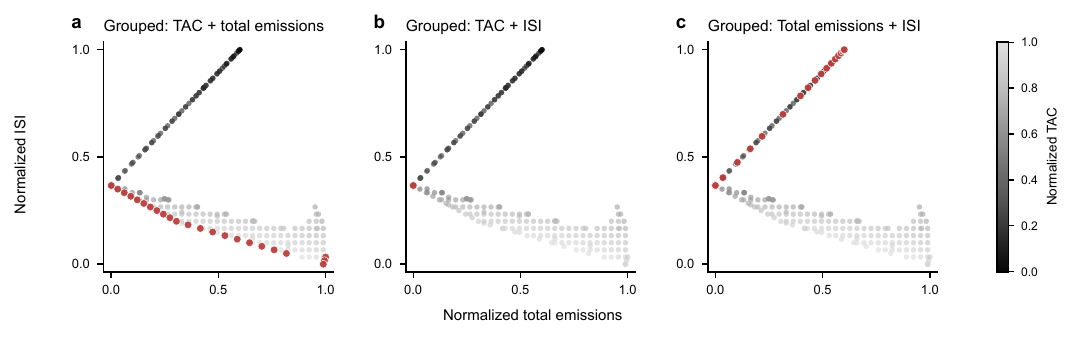}
\caption{Condition~1 candidates for the three possible two-objective groupings, shown in a two-dimensional projection of the three-objective Pareto approximation. All panels plot normalized total emissions against normalized ISI, and gray level denotes normalized TAC. Red markers denote reduced-model candidates that remain nondominated after combination with the full three-objective approximation. From left to right, the grouped pairs are TAC with total emissions, TAC with ISI, and total emissions with ISI.}
\label{fig:ccus_condition1_groupings}
\end{figure}

The two-dimensional projection in Fig.~\ref{fig:ccus_condition1_groupings} provides the corresponding downstream view of the three candidate groupings. Red markers denote reduced-model candidates that remain nondominated after combination with the full three-objective Pareto approximation. When emissions and ISI are grouped and TAC is retained, the surviving candidates follow a compact branch of the full projection, consistent with the smallest conditional information loss reported in Table~\ref{tab:ccus_pair_diagnostics}. The other two groupings preserve larger conditional variation in the grouped objectives.

Under Condition~2, TAC and total emissions become the strongest pair. A cost-to-carbon ratio of $r_c=109.2896$ is used to match electricity cost with power-related emissions, treatment cost with the treatment emission factor, and sink processing cost with effective carbon loss. Marginal changes in treatment, transport energy, and sink loss therefore affect TAC and total emissions in closely related directions. Urea has zero effective carbon loss and zero sink processing cost under this condition, so the minimum-TAC and minimum-emissions designs both use the urea route.

\begin{figure}[htbp]
\centering
\includegraphics[width=\linewidth]{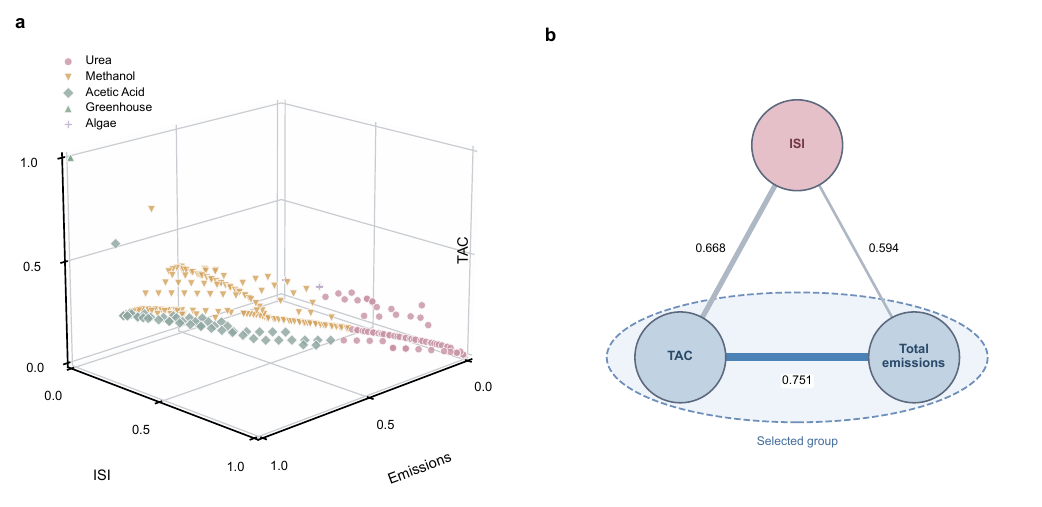}
\caption{Condition~2 CCUS Pareto approximation and ORCA objective graph. Panel (a) shows the normalized emissions, ISI, and TAC coordinates, with marker type denoting the dominant sink branch. Panel (b) shows the ORCA correlation strengths. The dashed enclosure denotes the detected group $\{\mathrm{TAC},\mathrm{emissions}\}\mid\{\mathrm{ISI}\}$.}
\label{fig:ccus_condition2_graph}
\end{figure}

The safety coefficients are intentionally separated from the carbon-loss ordering. Urea and saline storage have the largest safety coefficients despite their low carbon losses, whereas greenhouse and acetic acid have the smallest safety coefficients despite larger carbon losses. The transport and treatment safety coefficients are both reduced to 1, making ISI more strongly controlled by sink allocation. The minimum-ISI design consequently uses the greenhouse route, while TAC and emissions remain aligned around urea and other economically and environmentally similar routes. Figure~\ref{fig:ccus_condition2_graph} shows this objective graph beside the Pareto approximation, which contains methanol, urea, acetic-acid, greenhouse, and algae branches.

\begin{figure}[htbp]
\centering
\includegraphics[width=\linewidth]{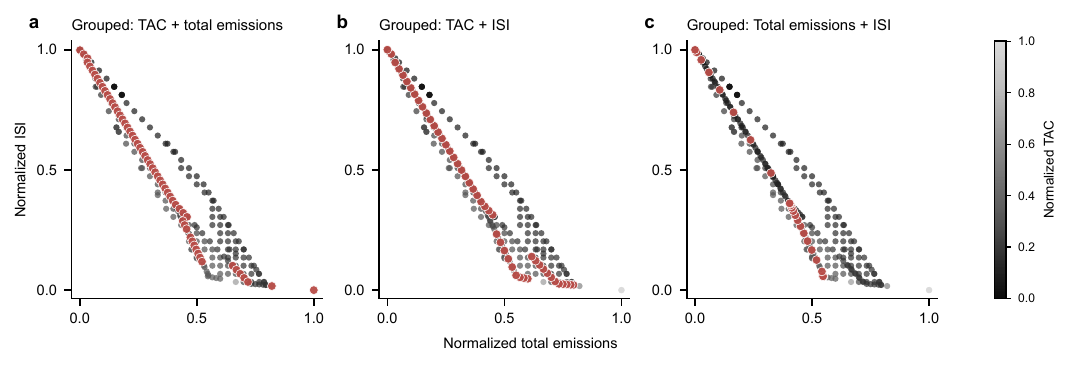}
\caption{Condition~2 candidates for the three possible two-objective groupings. All panels plot normalized total emissions against normalized ISI, and gray level denotes normalized TAC. Red markers denote grouped-model candidates that remain nondominated after combination with the full three-objective Pareto approximation. From left to right, the grouped pairs are TAC with total emissions, TAC with ISI, and total emissions with ISI.}
\label{fig:ccus_condition2_groupings}
\end{figure}

The Pareto geometry supports the same interpretation. After projecting the three-objective points and reapplying dominance, only two points remain nondominated in the TAC-emissions plane, compared with 40 in the TAC-ISI plane and 60 in the emissions-ISI plane. TAC and emissions therefore vary along an almost common economic-carbon direction, while ISI provides most of the independent tradeoff. Figure~\ref{fig:ccus_condition2_groupings} shows the optimized candidates associated with the three possible groupings.

The comparison shows why objective grouping requires analysis of the complete optimization formulation, rather than intuition based on the objective names. Under Condition~1, shared throughput, treatment, transport, and sink penalties align emissions with ISI. Under Condition~2, matched economic and carbon coefficients align TAC with emissions, while the independent safety ordering separates ISI. ORCA detects this reorientation without requiring either Pareto approximation as an input.

\section{Conclusion}
\label{sec:conclusion}

This work introduces ORCA for the a priori detection of objective groups in nonlinear many-objective optimization problems. Its central contribution is to identify objective correlation structure directly from the formulation, without first constructing a high-dimensional Pareto approximation. Inspired by outer approximation, the method combines local linearizations at selected feasible points with constraint-informed objective comparisons and community detection. This approach accommodates the variation of objective gradients and constraint geometry across the feasible region. It therefore makes objective grouping available as a preprocessing step for dimensionality reduction, rather than an analysis that depends on an already generated Pareto solution set.

The DTLZ5 and DTLZ6 benchmarks demonstrate recovery of prescribed objective groups with up to 20 objectives. The DTLZ5 downstream studies show improved empirical solution quality after reduction, while DTLZ9 demonstrates that nonlinear constraint information can distinguish groups that raw gradient cosine cannot identify. The sampling sensitivity results highlight the joint influence of step size and the number of generated points on grouping accuracy. In the nonlinear CCUS network, ORCA detects the change from an emissions and safety grouping to a cost and emissions grouping as model parameters change. Conditional information loss analyses support both selections, linking the a priori grouping to the tradeoff structure observed in the subsequent Pareto analysis.

Future work will investigate adaptive sampling, automatic determination of the number of objective groups, and a joint treatment of simultaneously active constraints. Projecting objective directions into a shared local tangent space may provide a more comprehensive description of relationships induced by constraints. Further applications to nonlinear engineering models with larger objective sets will assess the benefits of a priori objective grouping for computation and decision making.

\section*{Acknowledgements}
Funding support from the National Science Foundation (NSF) CAREER Award (CBET-2237284) is acknowledged.

\section*{Conflict of interest}

The authors declare that they have no conflict of interest.

\section*{Data availability}
The ORCA source code, the data underlying the figures and tables, and the input and numerical results for the CCUS case studies are available at \url{https://github.com/beam4869/NonORCA.py/tree/experiments}.

\bibliographystyle{spbasic}
\bibliography{refs}

\clearpage
\input{appendix}

\end{document}

%% file: appendix.tex
\appendix
\renewcommand{\thesection}{Appendix~\Alph{section}}
\renewcommand{\thesubsection}{\Alph{section}.\arabic{subsection}}
\setcounter{equation}{0}
\setcounter{table}{0}
\renewcommand{\theequation}{\Alph{section}\arabic{equation}}
\renewcommand{\thetable}{\Alph{section}\arabic{table}}
\renewcommand{\theHequation}{appendix.\Alph{section}.\arabic{equation}}
\renewcommand{\theHtable}{appendix.\Alph{section}.\arabic{table}}

\section{Supplementary information}
\label{app:supplement}

This appendix provides the supporting DTLZ5$(5,12)$ downstream optimization study together with the mathematical formulation, parameter values, numerical protocol, and Pareto endpoints for the carbon capture, utilization, and storage (CCUS) network case study in the main manuscript.

\subsection{DTLZ5$(5,12)$ supporting downstream study}
\label{sec:si_dtlz}

To complement the DTLZ5$(5,16)$ downstream comparison in the main manuscript, we evaluate DTLZ5$(5,12)$, whose prescribed objective partition is
\[
\{f_1,\ldots,f_8\},\{f_9\},\{f_{10}\},\{f_{11}\},\{f_{12}\}.
\]
ORCA recovers this partition with an adjusted Rand index (ARI) of one and reduces the 12-objective problem to five objectives by replacing the aligned block with its arithmetic mean while retaining the four singleton objectives. Both the full and reduced NSGA-III formulations are run for 100 generations using their natural reference-direction populations (7{,}800 evaluations for the full formulation and 3{,}500 for the reduced formulation) across 20 optimizer seeds.

Performance is evaluated in the original 12-objective space. Approximate hypervolume (HV) is estimated using 8{,}192 Sobol samples, and empirical inverted generational distance (IGD) is computed against the pooled nondominated archive formed from the compared outputs for each seed. The reported runtime measures NSGA-III execution only; the ORCA grouping is computed once prior to optimization.

Objective reduction lowers the evaluation count by 55.1\% and NSGA-III runtime by 53.2\%, while increasing approximate hypervolume by 33.3\% and decreasing empirical IGD by 87.8\%. Every optimizer seed achieves higher approximate hypervolume, lower empirical IGD, and shorter NSGA-III time after reduction, and all returned solutions satisfy the DTLZ variable bounds.

\subsection{CCUS model formulation}
\label{sec:si_model}

The continuous CCUS network consists of four emission sources and six candidate sinks: algae, greenhouse use, saline storage, methanol, urea, and acetic acid \citep{RohEtAl2019CCUPaths,LeonzioFoscoloZondervan2019CO2SupplyChain}. The formulation comprises 82 scaled continuous variables, 34 independent equality constraints, and 172 inequality and bound rows.

For source $s=1,\ldots,4$ and sink $k=1,\ldots,6$, the physical flow variables are source flow $R_s$, treated product flow $T_{sk}$, direct-use flow $U_{sk}$, treatment vent flow $V_{sk}$, and sink feed $F_k$. The implementation uses scaled variables $z\in[0,1]^{82}$ defined by
\begin{equation}
R_s=M_sz_s^R,
\qquad
(T_{sk},U_{sk},V_{sk})=M_s(z_{sk}^T,z_{sk}^U,z_{sk}^V),
\qquad
F_k=G_k^{\max}z_k^F.
\label{eq:si_scaling}
\end{equation}
The material-balance equality constraints are
\begin{align}
R_s-\sum_k(T_{sk}+U_{sk}+V_{sk})&=0,\label{eq:si_source_balance}\\
\eta_c(T_{sk}+V_{sk})y_s-T_{sk}y_s^T&=0,\label{eq:si_treatment_balance}\\
F_k-\sum_s(T_{sk}+U_{sk})&=0,\label{eq:si_sink_balance}
\end{align}
where $y_s$ and $y_s^T$ denote untreated and treated carbon fractions, and $\eta_c=0.90$ is the capture efficiency. Sink purity requirements are enforced by
\begin{equation}
F_k Z_k^{\min}
\leq
\sum_s\left(T_{sk}y_s^T+U_{sk}y_s\right).
\label{eq:si_purity}
\end{equation}
Additional linear inequalities enforce sink capacities, a 0.40 net-capture target, and variable bounds. The minimum algae-flow requirement is zero under both conditions.

The three objectives are total annualized cost (TAC), total emissions, and the inherent safety index (ISI):
\begin{align}
f_{\mathrm{TAC}}={}&
C_{\mathrm{treatment}}
+C_{\mathrm{compressor}}^{\mathrm{cap}}
+C_{\mathrm{compressor}}^{\mathrm{op}}
+C_{\mathrm{pump}}^{\mathrm{cap}}
+C_{\mathrm{pump}}^{\mathrm{op}}
+C_{\mathrm{pipeline}}
+C_{\mathrm{sink}},
\label{eq:si_tac}\\
f_{\mathrm{emissions}}={}&
E_{\mathrm{uncaptured}}
+E_{\mathrm{treatment}}
+E_{\mathrm{transport}}
+E_{\mathrm{sink}},
\label{eq:si_emissions}\\
f_{\mathrm{ISI}}={}&
\sum_k r_k^{\mathrm{sink}}
\frac{\sum_s(T_{sk}+U_{sk})}{G_k^{\max}}
+r^{\mathrm{transport}}
\frac{\sum_sR_s}{\sum_sM_s}
+r^{\mathrm{treatment}}
\frac{\sum_{s,k}(T_{sk}+V_{sk})}{\sum_sM_s}.
\label{eq:si_isi}
\end{align}
TAC is reported in annualized model-cost units, total emissions in kt~$\mathrm{CO}_2$/yr, and ISI as a dimensionless index.

Let $Q_{sk}=T_{sk}+U_{sk}$ denote the combined treated and direct-use flow on route $(s,k)$, and let $Q_k=\sum_s Q_{sk}$ denote the total delivery to sink $k$. Nonlinearity enters $f_{\mathrm{TAC}}$ through smoothed economies-of-scale expressions in the compressor capital cost and pipeline diameter:
\begin{equation}
\phi_{sk}^{\mathrm{comp}}(Q_{sk})
=\left[\left(\frac{w_{sk}^{c}Q_{sk}}{224}\right)^{2}+\delta^{2}\right]^{0.42},
\qquad
D_{sk}(Q_k)
=\left[\left(\chi_{sk}Q_k\right)^{2}+\delta^{2}\right]^{1/4},
\label{eq:si_nonlinear}
\end{equation}
where $w_{sk}^{c}$ is the fixed compressor coefficient, $\chi_{sk}$ collects fixed fluid-property and velocity parameters, and $\delta>0$ is a small smoothing constant ensuring differentiability at zero flow. The compressor capital cost $C_{\mathrm{compressor}}^{\mathrm{cap}}$ is linear in $\phi_{sk}^{\mathrm{comp}}(Q_{sk})$, and the pipeline cost $C_{\mathrm{pipeline}}$ is affine in $D_{sk}(Q_k)$. Away from zero flow, these terms scale approximately as $Q_{sk}^{0.84}$ and $Q_k^{1/2}$, respectively. All remaining objective terms and network constraints are affine in the flow variables; complete algebraic expressions are provided in the accompanying code repository.

\subsection{Supply-chain parameters}
\label{sec:si_conditions}

Condition~1 corresponds to the baseline direct-use expansion setting, whereas Condition~2 modifies the economic, emissions, and safety parameters to align marginal cost and emissions while separating the sink safety ordering. Table~\ref{tab:si_system_parameters} summarizes the system-wide parameters, and Table~\ref{tab:si_sink_parameters} lists the sink-level parameters.

\begin{table}[htbp]
\caption{System-wide parameters for the two CCUS conditions.}
\label{tab:si_system_parameters}
\centering
\small
\begin{tabular}{lcc}
\toprule
Parameter & Condition 1 & Condition 2\\
\midrule
Source availability $M_s$ & $(357,1260,399,3426)$ & $(357,1050,350,2800)$\\
Power price & 0.020 & 0.080\\
Power carbon intensity & 0.366 & 0.732\\
Treatment emission factor & 0.0338 & 0.0676\\
Treatment cost by source & $(0,29,43,35)$ & $(7.388,7.388,7.388,7.388)$\\
Source capture fraction & 0.99 & 1.00\\
Transport safety coefficient & 12 & 1\\
Treatment safety coefficient & 19 & 1\\
Pump-power coefficients & original array & zero\\
\bottomrule
\end{tabular}
\end{table}

Under Condition~2, the cost-to-carbon ratio is defined as
\begin{equation}
r_c=\frac{1000p_{\mathrm{electricity}}}{I_{\mathrm{carbon}}}
=109.2896.
\label{eq:si_cost_carbon_ratio}
\end{equation}
Setting the treatment cost to $r_c$ times the treatment emission factor and the sink processing cost to $c_k^{\mathrm{sink}}=r_c\mu_k$ aligns the marginal treatment, electricity, and sink-loss contributions of TAC with those of total emissions.

\begin{table}[htbp]
\caption{Sink-level parameters for both CCUS conditions. $G_k^{\max}$ is capacity, $Z_k^{\min}$ is the minimum product carbon fraction, $\mu_k$ is effective carbon loss, $r_k^{\mathrm{sink}}$ is the sink safety coefficient, and $c_k^{\mathrm{sink}}$ is sink processing cost.}
\label{tab:si_sink_parameters}
\centering
\footnotesize
\setlength{\tabcolsep}{3.2pt}
\begin{tabular}{llrrrrr}
\toprule
Sink & Condition & $G_k^{\max}$ & $Z_k^{\min}$ & $\mu_k$ & $r_k^{\mathrm{sink}}$ & $c_k^{\mathrm{sink}}$\\
\midrule
Algae & 1 & 300 & 0.060 & 0.22 & 7 & $-7.00$\\
Algae & 2 & 250 & 0.060 & 0.30 & 2 & 32.79\\
Greenhouse & 1 & 1400 & 0.200 & 0.16 & 3 & $-5.00$\\
Greenhouse & 2 & 1000 & 0.200 & 0.45 & 1 & 49.18\\
Saline storage & 1 & 1400 & 0.950 & 0.00 & 18 & 9.00\\
Saline storage & 2 & 650 & 0.950 & 0.02 & 60 & 2.19\\
Methanol & 1 & 756 & 0.999 & 0.18 & 32 & $-20.00$\\
Methanol & 2 & 500 & 0.999 & 0.30 & 2 & 32.79\\
Urea & 1 & 900 & 0.999 & 0.12 & 25 & $-17.00$\\
Urea & 2 & 700 & 0.999 & 0.00 & 60 & 0.00\\
Acetic acid & 1 & 913 & 0.999 & 0.30 & 30 & $-26.00$\\
Acetic acid & 2 & 500 & 0.999 & 0.40 & 1 & 43.72\\
\bottomrule
\end{tabular}
\end{table}

\subsection{CCUS numerical protocol and Pareto endpoints}
\label{sec:si_protocol}

Each ORCA repetition starts from deterministic multistart solutions of the three single-objective subproblems and generates $R=40$ additional feasible points per anchor with step length $\eta=0.03$, yielding 123 sampled points per repetition. We ran 20 repetitions for Condition~1 and 10 repetitions for Condition~2. Pairwise interactions were aggregated with $\alpha_w=0.9$, $\beta_w=100$, and unit weight for equality constraints. With target group count $G=2$, both Leiden community detection and average-linkage clustering recovered $\{\mathrm{TAC}\}\mid\{\mathrm{emissions},\mathrm{ISI}\}$ in all 20 Condition~1 repetitions and $\{\mathrm{TAC},\mathrm{emissions}\}\mid\{\mathrm{ISI}\}$ in all 10 Condition~2 repetitions. A step-length check at $\eta\in\{0.01,0.03,0.05\}$ under Condition~2 consistently retained TAC with total emissions as the strongest pair.

\begingroup\interlinepenalty=10000
Three-objective Pareto approximations were computed via augmented $\varepsilon$-constraint scalarizations with three deterministic starts per grid point. The primary sweep minimized TAC over a $31\times31$ emissions--ISI grid, supplemented by two $7\times7$ sweeps minimizing emissions and ISI. Accepted solutions were merged, deduplicated in normalized objective space, and filtered by three-objective nondominance, yielding 225 unique nondominated points for Condition~1 (45 urea-, 73 saline-storage-, and 107 greenhouse-dominant) and 279 points for Condition~2 (146 methanol-, 77 urea-, 50 acetic-acid-, 3 greenhouse-, and 3 algae-dominant). Table~\ref{tab:si_endpoints} reports the single-objective endpoints extracted from these approximations. Conditional information loss \citep{RussellAllman2023Sustainable} was evaluated using 11 attained levels of the retained objective and 21 augmented $\varepsilon$ levels per slice, producing the mean conditional losses reported in Table~\ref{tab:ccus_pair_diagnostics}.
\par\endgroup

\begin{table}[htbp]
\caption{Objective endpoints from the two CCUS Pareto approximations. TAC is reported in millions of model-cost units.}
\label{tab:si_endpoints}
\centering
\footnotesize
\setlength{\tabcolsep}{4pt}
\begin{tabular}{llrrrr}
\toprule
Condition & Minimized objective & Main sink & TAC & Emissions & ISI\\
\midrule
1 & TAC & Urea & 2.541 & 88.319 & 20.357\\
1 & Emissions & Saline storage & 11.929 & 32.500 & 10.108\\
1 & ISI & Greenhouse & 33.243 & 124.461 & 4.169\\
\midrule
2 & TAC & Urea & 2.107 & 13.066 & 39.357\\
2 & Emissions & Urea & 2.108 & 13.051 & 39.386\\
2 & ISI & Greenhouse & 33.625 & 501.592 & 2.252\\
\bottomrule
\end{tabular}
\end{table}

%% file: refs.bib
@incollection{AllmanWang2026ManyObjectiveTools,
  author    = {Andrew Allman and Hongxuan Wang},
  title     = {Many Objective Optimization Tools for Sustainable Decision-Making},
  booktitle = {Optimization of Sustainable Process Systems: Multiscale Models and Uncertainties},
  editor    = {Can Li},
  publisher = {Wiley},
  pages     = {135--153},
  year      = {2026},
  doi       = {10.1002/9781394205646.ch5},
  url       = {https://doi.org/10.1002/9781394205646.ch5}
}

@inproceedings{WangAllman2025NonlinearORCA,
  author    = {Hongxuan Wang and Andrew Allman},
  title     = {A Novel Objective Reduction Algorithm for Nonlinear Many-Objective Optimization Problems},
  booktitle = {Systems and Control Transactions},
  volume    = {4},
  pages     = {1456--1461},
  year      = {2025},
  doi       = {10.69997/sct.108915},
  url       = {https://doi.org/10.69997/sct.108915}
}

@article{WangAllman2024DemandResponse,
  author  = {Hongxuan Wang and Andrew Allman},
  title   = {Analysis of the Correlating or Competing Nature of Cost-Driven and Emissions-Driven Demand Response},
  journal = {Computers \& Chemical Engineering},
  volume  = {181},
  eid     = {108520},
  year    = {2024},
  doi     = {10.1016/j.compchemeng.2023.108520},
  url     = {https://doi.org/10.1016/j.compchemeng.2023.108520}
}

@inproceedings{WangAllman2024UncertainObjectives,
  author    = {Hongxuan Wang and Andrew Allman},
  title     = {Dimensionality Reduction in Optimal Process Design with Many Uncertain Sustainability Objectives},
  booktitle = {Systems and Control Transactions},
  volume    = {3},
  pages     = {920--926},
  year      = {2024},
  doi       = {10.69997/sct.177814},
  url       = {https://doi.org/10.69997/sct.177814}
}

@article{RussellAllman2023Sustainable,
  author  = {Justin M. Russell and Andrew Allman},
  title   = {Sustainable Decision Making for Chemical Process Systems via Dimensionality Reduction of Many Objective Problems},
  journal = {AIChE Journal},
  volume  = {69},
  number  = {2},
  eid     = {e17962},
  year    = {2023},
  doi     = {10.1002/aic.17962},
  url     = {https://doi.org/10.1002/aic.17962}
}

@article{HakanenAllmendinger2021MOOEngineering,
  author  = {Jussi Hakanen and Richard Allmendinger},
  title   = {Multiobjective Optimization and Decision Making in Engineering Sciences},
  journal = {Optimization and Engineering},
  volume  = {22},
  number  = {2},
  pages   = {1031--1037},
  year    = {2021},
  doi     = {10.1007/s11081-021-09627-x},
  url     = {https://doi.org/10.1007/s11081-021-09627-x}
}

@incollection{FlemingPurshouseLygoe2005ManyObjectiveEngineering,
  author    = {Peter J. Fleming and Robin C. Purshouse and Robert J. Lygoe},
  title     = {Many-Objective Optimization: An Engineering Design Perspective},
  booktitle = {Evolutionary Multi-Criterion Optimization},
  series    = {Lecture Notes in Computer Science},
  publisher = {Springer},
  pages     = {14--32},
  year      = {2005},
  doi       = {10.1007/978-3-540-31880-4_2},
  url       = {https://doi.org/10.1007/978-3-540-31880-4_2}
}

@article{PurshouseFleming2007ManyConflicting,
  author  = {Robin C. Purshouse and Peter J. Fleming},
  title   = {On the Evolutionary Optimization of Many Conflicting Objectives},
  journal = {IEEE Transactions on Evolutionary Computation},
  volume  = {11},
  number  = {6},
  pages   = {770--784},
  year    = {2007},
  doi     = {10.1109/TEVC.2007.910138},
  url     = {https://doi.org/10.1109/TEVC.2007.910138}
}

@inproceedings{IshibuchiTsukamotoNojima2008Review,
  author    = {Hisao Ishibuchi and Noritaka Tsukamoto and Yusuke Nojima},
  title     = {Evolutionary Many-Objective Optimization: A Short Review},
  booktitle = {2008 IEEE Congress on Evolutionary Computation},
  pages     = {2419--2426},
  year      = {2008},
  doi       = {10.1109/CEC.2008.4631121},
  url       = {https://doi.org/10.1109/CEC.2008.4631121}
}

@article{LiWangZhangIshibuchi2018Comparative,
  author  = {Kaiwen Li and Rui Wang and Tao Zhang and Hisao Ishibuchi},
  title   = {Evolutionary Many-Objective Optimization: A Comparative Study of the State-of-the-Art},
  journal = {IEEE Access},
  volume  = {6},
  pages   = {26194--26214},
  year    = {2018},
  doi     = {10.1109/ACCESS.2018.2832181},
  url     = {https://doi.org/10.1109/ACCESS.2018.2832181}
}

@article{DebJain2014NSGAIII,
  author  = {Kalyanmoy Deb and Himanshu Jain},
  title   = {An Evolutionary Many-Objective Optimization Algorithm Using Reference-Point-Based Nondominated Sorting Approach, Part I: Solving Problems With Box Constraints},
  journal = {IEEE Transactions on Evolutionary Computation},
  volume  = {18},
  number  = {4},
  pages   = {577--601},
  year    = {2014},
  doi     = {10.1109/TEVC.2013.2281535},
  url     = {https://doi.org/10.1109/TEVC.2013.2281535}
}

@article{ZhangLi2007MOEAD,
  author  = {Qingfu Zhang and Hui Li},
  title   = {{MOEA/D}: A Multiobjective Evolutionary Algorithm Based on Decomposition},
  journal = {IEEE Transactions on Evolutionary Computation},
  volume  = {11},
  number  = {6},
  pages   = {712--731},
  year    = {2007},
  doi     = {10.1109/TEVC.2007.892759},
  url     = {https://doi.org/10.1109/TEVC.2007.892759}
}

@inproceedings{DebThieleLaumannsZitzler2002DTLZ,
  author    = {Kalyanmoy Deb and Lothar Thiele and Marco Laumanns and Eckart Zitzler},
  title     = {Scalable Multi-Objective Optimization Test Problems},
  booktitle = {Proceedings of the 2002 Congress on Evolutionary Computation},
  volume    = {1},
  pages     = {825--830},
  year      = {2002},
  doi       = {10.1109/CEC.2002.1007032},
  url       = {https://doi.org/10.1109/CEC.2002.1007032}
}

@techreport{DebSaxena2005Dimensionality,
  author      = {Kalyanmoy Deb and Dhish Kumar Saxena},
  title       = {On Finding Pareto-Optimal Solutions Through Dimensionality Reduction for Certain Large-Dimensional Multi-Objective Optimization Problems},
  institution = {Kanpur Genetic Algorithms Laboratory, Indian Institute of Technology Kanpur},
  number      = {KanGAL Report 2005011},
  year        = {2005},
  url         = {https://www.egr.msu.edu/~kdeb/papers/k2005011.pdf}
}

@article{AllmendingerEtAl2022IncreaseObjectives,
  author  = {Richard Allmendinger and Andrzej Jaszkiewicz and Arnaud Liefooghe and Christiane Tammer},
  title   = {What If We Increase the Number of Objectives? Theoretical and Empirical Implications for Many-Objective Combinatorial Optimization},
  journal = {Computers \& Operations Research},
  volume  = {145},
  eid     = {105857},
  year    = {2022},
  doi     = {10.1016/j.cor.2022.105857},
  url     = {https://doi.org/10.1016/j.cor.2022.105857}
}

@book{Miettinen1998NonlinearMOO,
  author    = {Kaisa Miettinen},
  title     = {Nonlinear Multiobjective Optimization},
  series    = {International Series in Operations Research \& Management Science},
  publisher = {Springer},
  year      = {1998},
  doi       = {10.1007/978-1-4615-5563-6},
  url       = {https://doi.org/10.1007/978-1-4615-5563-6}
}

@incollection{BrockhoffZitzler2006AreAllObjectives,
  author    = {Dimo Brockhoff and Eckart Zitzler},
  title     = {Are All Objectives Necessary? On Dimensionality Reduction in Evolutionary Multiobjective Optimization},
  booktitle = {Parallel Problem Solving from Nature -- PPSN IX},
  series    = {Lecture Notes in Computer Science},
  publisher = {Springer},
  pages     = {533--542},
  year      = {2006},
  doi       = {10.1007/11844297_54},
  url       = {https://doi.org/10.1007/11844297_54}
}

@article{BrockhoffZitzler2009ObjectiveReduction,
  author  = {Dimo Brockhoff and Eckart Zitzler},
  title   = {Objective Reduction in Evolutionary Multiobjective Optimization: Theory and Applications},
  journal = {Evolutionary Computation},
  volume  = {17},
  number  = {2},
  pages   = {135--166},
  year    = {2009},
  doi     = {10.1162/evco.2009.17.2.135},
  url     = {https://doi.org/10.1162/evco.2009.17.2.135}
}

@article{SaxenaEtAl2013ObjectiveReduction,
  author  = {Dhish Kumar Saxena and Jo{\~a}o A. Duro and Ashutosh Tiwari and Kalyanmoy Deb and Qingfu Zhang},
  title   = {Objective Reduction in Many-Objective Optimization: Linear and Nonlinear Algorithms},
  journal = {IEEE Transactions on Evolutionary Computation},
  volume  = {17},
  number  = {1},
  pages   = {77--99},
  year    = {2013},
  doi     = {10.1109/TEVC.2012.2185847},
  url     = {https://doi.org/10.1109/TEVC.2012.2185847}
}

@article{deFreitasFlemingGuimaraes2015AggregationTrees,
  author  = {Alan R. R. de Freitas and Peter J. Fleming and Frederico G. Guimar{\~a}es},
  title   = {Aggregation Trees for Visualization and Dimension Reduction in Many-Objective Optimization},
  journal = {Information Sciences},
  volume  = {298},
  pages   = {288--314},
  year    = {2015},
  doi     = {10.1016/j.ins.2014.11.044},
  url     = {https://doi.org/10.1016/j.ins.2014.11.044}
}

@article{GuoWangWang2013ObjectiveClustering,
  author  = {Xiaofang Guo and Yuping Wang and Xiaoli Wang},
  title   = {Using Objective Clustering for Solving Many-Objective Optimization Problems},
  journal = {Mathematical Problems in Engineering},
  volume  = {2013},
  pages   = {1--12},
  year    = {2013},
  doi     = {10.1155/2013/584909},
  url     = {https://doi.org/10.1155/2013/584909}
}

@article{YuanEtAl2018ObjectiveReduction,
  author  = {Yuan Yuan and Yew-Soon Ong and Abhishek Gupta and Hua Xu},
  title   = {Objective Reduction in Many-Objective Optimization: Evolutionary Multiobjective Approaches and Comprehensive Analysis},
  journal = {IEEE Transactions on Evolutionary Computation},
  volume  = {22},
  number  = {2},
  pages   = {189--210},
  year    = {2018},
  doi     = {10.1109/TEVC.2017.2672668},
  url     = {https://doi.org/10.1109/TEVC.2017.2672668}
}

@article{ZhenEtAl2020Visualising,
  author  = {Liangli Zhen and Miqing Li and Dezhong Peng and Xin Yao},
  title   = {Objective Reduction for Visualising Many-Objective Solution Sets},
  journal = {Information Sciences},
  volume  = {512},
  pages   = {278--294},
  year    = {2020},
  doi     = {10.1016/j.ins.2019.04.014},
  url     = {https://doi.org/10.1016/j.ins.2019.04.014}
}

@article{CheungGuLiu2016ObjectiveExtraction,
  author  = {Cheung, Yiu-ming and Fangqing Gu and Hai-Lin Liu},
  title   = {Objective Extraction for Many-Objective Optimization Problems: Algorithm and Test Problems},
  journal = {IEEE Transactions on Evolutionary Computation},
  volume  = {20},
  number  = {5},
  pages   = {755--772},
  year    = {2016},
  doi     = {10.1109/TEVC.2016.2519758},
  url     = {https://doi.org/10.1109/TEVC.2016.2519758}
}

@article{LiangEtAl2018MIC,
  author  = {Yi Liang and Wangli He and Weimin Zhong and Feng Qian},
  title   = {Objective Reduction Particle Swarm Optimizer Based on Maximal Information Coefficient for Many-Objective Problems},
  journal = {Neurocomputing},
  volume  = {281},
  pages   = {1--11},
  year    = {2018},
  doi     = {10.1016/j.neucom.2017.09.033},
  url     = {https://doi.org/10.1016/j.neucom.2017.09.033}
}

@incollection{ChughEtAl2023Correlations,
  author    = {T. Chugh and A. Gaspar-Cunha and A. H. Deutz and J. A. Duro and D. C. Oara and A. Rahat},
  title     = {Identifying Correlations in Understanding and Solving Many-Objective Optimisation Problems},
  booktitle = {Many-Criteria Optimization and Decision Analysis},
  series    = {Natural Computing Series},
  publisher = {Springer},
  pages     = {241--267},
  year      = {2023},
  doi       = {10.1007/978-3-031-25263-1_9},
  url       = {https://doi.org/10.1007/978-3-031-25263-1_9}
}

@article{ZhengEtAl2019TowardsManyObjective,
  author  = {J. H. Zheng and Y. N. Kou and Z. X. Jing and Q. H. Wu},
  title   = {Towards Many-Objective Optimization: Objective Analysis, Multi-Objective Optimization and Decision-Making},
  journal = {IEEE Access},
  volume  = {7},
  pages   = {93742--93751},
  year    = {2019},
  doi     = {10.1109/ACCESS.2019.2926493},
  url     = {https://doi.org/10.1109/ACCESS.2019.2926493}
}

@article{GuillenGosalbez2011MILPObjectiveReduction,
  author  = {Gonzalo Guill{\'e}n-Gos{\'a}lbez},
  title   = {A Novel {MILP}-Based Objective Reduction Method for Multi-Objective Optimization: Application to Environmental Problems},
  journal = {Computers \& Chemical Engineering},
  volume  = {35},
  number  = {8},
  pages   = {1469--1477},
  year    = {2011},
  doi     = {10.1016/j.compchemeng.2011.02.001},
  url     = {https://doi.org/10.1016/j.compchemeng.2011.02.001}
}

@article{MarlerArora2010WeightedSum,
  author  = {R. Timothy Marler and Jasbir S. Arora},
  title   = {The Weighted Sum Method for Multi-Objective Optimization: New Insights},
  journal = {Structural and Multidisciplinary Optimization},
  volume  = {41},
  number  = {6},
  pages   = {853--862},
  year    = {2010},
  doi     = {10.1007/s00158-009-0460-7},
  url     = {https://doi.org/10.1007/s00158-009-0460-7}
}

@article{Mavrotas2009EpsilonConstraint,
  author  = {George Mavrotas},
  title   = {Effective Implementation of the Epsilon-Constraint Method in Multi-Objective Mathematical Programming Problems},
  journal = {Applied Mathematics and Computation},
  volume  = {213},
  number  = {2},
  pages   = {455--465},
  year    = {2009},
  doi     = {10.1016/j.amc.2009.03.037},
  url     = {https://doi.org/10.1016/j.amc.2009.03.037}
}

@article{DuranGrossmann1986OuterApproximation,
  author  = {Marco A. Duran and Ignacio E. Grossmann},
  title   = {An Outer-Approximation Algorithm for a Class of Mixed-Integer Nonlinear Programs},
  journal = {Mathematical Programming},
  volume  = {36},
  number  = {3},
  pages   = {307--339},
  year    = {1986},
  doi     = {10.1007/BF02592064},
  url     = {https://doi.org/10.1007/BF02592064}
}

@article{FletcherLeyffer1994OuterApproximation,
  author  = {Roger Fletcher and Sven Leyffer},
  title   = {Solving Mixed Integer Nonlinear Programs by Outer Approximation},
  journal = {Mathematical Programming},
  volume  = {66},
  number  = {1--3},
  pages   = {327--349},
  year    = {1994},
  doi     = {10.1007/BF01581153},
  url     = {https://doi.org/10.1007/BF01581153}
}

@article{FliegeSvaiter2000SteepestDescent,
  author  = {J{\"o}rg Fliege and Benar Fux Svaiter},
  title   = {Steepest Descent Methods for Multicriteria Optimization},
  journal = {Mathematical Methods of Operations Research},
  volume  = {51},
  number  = {3},
  pages   = {479--494},
  year    = {2000},
  doi     = {10.1007/s001860000043},
  url     = {https://doi.org/10.1007/s001860000043}
}

@article{Desideri2012MGDA,
  author  = {Jean-Antoine D{\'e}sid{\'e}ri},
  title   = {Multiple-Gradient Descent Algorithm ({MGDA}) for Multiobjective Optimization},
  journal = {Comptes Rendus Math{\'e}matique},
  volume  = {350},
  number  = {5--6},
  pages   = {313--318},
  year    = {2012},
  doi     = {10.1016/j.crma.2012.03.014},
  url     = {https://doi.org/10.1016/j.crma.2012.03.014}
}

@article{AllmanTangDaoutidis2019DeCODe,
  author  = {Andrew Allman and Wentao Tang and Prodromos Daoutidis},
  title   = {{DeCODe}: A Community-Based Algorithm for Generating High-Quality Decompositions of Optimization Problems},
  journal = {Optimization and Engineering},
  volume  = {20},
  number  = {4},
  pages   = {1067--1084},
  year    = {2019},
  doi     = {10.1007/s11081-019-09450-5},
  url     = {https://doi.org/10.1007/s11081-019-09450-5}
}

@article{NewmanGirvan2004Community,
  author  = {M. E. J. Newman and M. Girvan},
  title   = {Finding and Evaluating Community Structure in Networks},
  journal = {Physical Review E},
  volume  = {69},
  number  = {2},
  eid     = {026113},
  year    = {2004},
  doi     = {10.1103/PhysRevE.69.026113},
  url     = {https://doi.org/10.1103/PhysRevE.69.026113}
}

@article{BlondelEtAl2008FastUnfolding,
  author  = {Vincent D. Blondel and Jean-Loup Guillaume and Renaud Lambiotte and Etienne Lefebvre},
  title   = {Fast Unfolding of Communities in Large Networks},
  journal = {Journal of Statistical Mechanics: Theory and Experiment},
  volume  = {2008},
  number  = {10},
  eid     = {P10008},
  year    = {2008},
  doi     = {10.1088/1742-5468/2008/10/P10008},
  url     = {https://doi.org/10.1088/1742-5468/2008/10/P10008}
}

@article{TraagWaltmanVanEck2019Leiden,
  author  = {Vincent A. Traag and Ludo Waltman and Nees Jan van Eck},
  title   = {From Louvain to Leiden: Guaranteeing Well-Connected Communities},
  journal = {Scientific Reports},
  volume  = {9},
  number  = {1},
  eid     = {5233},
  year    = {2019},
  doi     = {10.1038/s41598-019-41695-z},
  url     = {https://doi.org/10.1038/s41598-019-41695-z}
}

@article{RangaiahFengHoadley2020Tutorial,
  author  = {Gade Pandu Rangaiah and Zemin Feng and Andrew F. Hoadley},
  title   = {Multi-Objective Optimization Applications in Chemical Process Engineering: Tutorial and Review},
  journal = {Processes},
  volume  = {8},
  number  = {5},
  eid     = {508},
  year    = {2020},
  doi     = {10.3390/pr8050508},
  url     = {https://doi.org/10.3390/pr8050508}
}

@article{RohEtAl2019CCUPaths,
  author  = {Kosan Roh and Ali S. Al-Hunaidy and Hasan Imran and Jay H. Lee},
  title   = {Optimization-Based Identification of {CO2} Capture and Utilization Processing Paths for Life Cycle Greenhouse Gas Reduction and Economic Benefits},
  journal = {AIChE Journal},
  volume  = {65},
  number  = {7},
  eid     = {e16580},
  year    = {2019},
  doi     = {10.1002/aic.16580},
  url     = {https://doi.org/10.1002/aic.16580}
}

@article{LeonzioFoscoloZondervan2019CO2SupplyChain,
  author  = {Grazia Leonzio and Pier Ugo Foscolo and Edwin Zondervan},
  title   = {Sustainable Utilization and Storage of Carbon Dioxide: Analysis and Design of an Innovative Supply Chain},
  journal = {Computers \& Chemical Engineering},
  volume  = {131},
  eid     = {106569},
  year    = {2019},
  doi     = {10.1016/j.compchemeng.2019.106569},
  url     = {https://doi.org/10.1016/j.compchemeng.2019.106569}
}

@article{IshibuchiEtAl2016DegenerateFronts,
  author  = {Hisao Ishibuchi and Hiroyuki Masuda and Yusuke Nojima},
  title   = {Pareto Fronts of Many-Objective Degenerate Test Problems},
  journal = {IEEE Transactions on Evolutionary Computation},
  volume  = {20},
  number  = {5},
  pages   = {807--813},
  year    = {2016},
  doi     = {10.1109/TEVC.2015.2505784},
  url     = {https://doi.org/10.1109/TEVC.2015.2505784}
}

@article{WachterBiegler2006Ipopt,
  author  = {Andreas W{\"a}chter and Lorenz T. Biegler},
  title   = {On the Implementation of an Interior-Point Filter Line-Search Algorithm for Large-Scale Nonlinear Programming},
  journal = {Mathematical Programming},
  volume  = {106},
  number  = {1},
  pages   = {25--57},
  year    = {2006},
  doi     = {10.1007/s10107-004-0559-y},
  url     = {https://doi.org/10.1007/s10107-004-0559-y}
}

@article{EmmerichDeutz2018Tutorial,
  author  = {Michael T. M. Emmerich and Andr{\'e} H. Deutz},
  title   = {A Tutorial on Multiobjective Optimization: Fundamentals and Evolutionary Methods},
  journal = {Natural Computing},
  volume  = {17},
  number  = {3},
  pages   = {585--609},
  year    = {2018},
  doi     = {10.1007/s11047-018-9685-y},
  url     = {https://doi.org/10.1007/s11047-018-9685-y}
}

@article{DasDennis1998NBI,
  author  = {Indraneel Das and J. E. Dennis},
  title   = {Normal-Boundary Intersection: A New Method for Generating the {Pareto} Surface in Nonlinear Multicriteria Optimization Problems},
  journal = {SIAM Journal on Optimization},
  volume  = {8},
  number  = {3},
  pages   = {631--657},
  year    = {1998},
  doi     = {10.1137/S1052623496307510},
  url     = {https://doi.org/10.1137/S1052623496307510}
}

@article{Rosen1960GradientProjectionLinear,
  author  = {J. B. Rosen},
  title   = {The Gradient Projection Method for Nonlinear Programming. Part {I}. Linear Constraints},
  journal = {Journal of the Society for Industrial and Applied Mathematics},
  volume  = {8},
  number  = {1},
  pages   = {181--217},
  year    = {1960},
  doi     = {10.1137/0108011},
  url     = {https://doi.org/10.1137/0108011}
}

@article{Rosen1961GradientProjectionNonlinear,
  author  = {J. B. Rosen},
  title   = {The Gradient Projection Method for Nonlinear Programming. Part {II}. Nonlinear Constraints},
  journal = {Journal of the Society for Industrial and Applied Mathematics},
  volume  = {9},
  number  = {4},
  pages   = {514--532},
  year    = {1961},
  doi     = {10.1137/0109044},
  url     = {https://doi.org/10.1137/0109044}
}

@article{DuranGrossmann1986ProcessSynthesis,
  author  = {Marco A. Duran and Ignacio E. Grossmann},
  title   = {A Mixed-Integer Nonlinear Programming Algorithm for Process Systems Synthesis},
  journal = {AIChE Journal},
  volume  = {32},
  number  = {4},
  pages   = {592--606},
  year    = {1986},
  doi     = {10.1002/aic.690320408},
  url     = {https://doi.org/10.1002/aic.690320408}
}

@article{TangEtAl2018CommunityNMPC,
  author  = {Wentao Tang and Andrew Allman and Davood Babaei Pourkargar and Prodromos Daoutidis},
  title   = {Optimal Decomposition for Distributed Optimization in Nonlinear Model Predictive Control through Community Detection},
  journal = {Computers \& Chemical Engineering},
  volume  = {111},
  pages   = {43--54},
  year    = {2018},
  doi     = {10.1016/j.compchemeng.2017.12.010},
  url     = {https://doi.org/10.1016/j.compchemeng.2017.12.010}
}

@article{SilihEtAl2008MechanicalStructures,
  author  = {{\v{S}}ilih, S. and {\v{Z}}ula, T. and Kravanja, Z. and Kravanja, S.},
  title   = {{MINLP} Optimization of Mechanical Structures},
  journal = {American Journal of Applied Sciences},
  volume  = {5},
  number  = {1},
  pages   = {48--54},
  year    = {2008},
  doi     = {10.3844/ajassp.2008.48.54},
  url     = {https://doi.org/10.3844/ajassp.2008.48.54}
}

@article{PangEtAl2021UnitCommitmentOA,
  author  = {Xiali Pang and Haiyan Zheng and Liying Huang and Yumei Liang},
  title   = {Outer Approximation Method for the Unit Commitment Problem with Wind Curtailment and Pollutant Emission},
  journal = {Mathematics},
  volume  = {9},
  number  = {21},
  pages   = {2686},
  year    = {2021},
  doi     = {10.3390/math9212686},
  url     = {https://doi.org/10.3390/math9212686}
}

@article{SegoviaEtAl2021DistributedMPC,
  author  = {Pau Segovia and Vicen{\c{c}} Puig and Eric Duviella and Lucien Etienne},
  title   = {Distributed Model Predictive Control Using Optimality Condition Decomposition and Community Detection},
  journal = {Journal of Process Control},
  volume  = {99},
  pages   = {54--68},
  year    = {2021},
  doi     = {10.1016/j.jprocont.2021.01.007},
  url     = {https://doi.org/10.1016/j.jprocont.2021.01.007}
}

@article{Wang2026MachineLearning,
  author  = {Wang, Hongxuan and Allman, Andrew},
  title   = {Machine learning driven many-objective moving horizon scheduling optimization},
  journal = {AIChE Journal},
  year    = {2026},
  pages   = {e70657},
  doi     = {10.1002/aic.70657}
}

@article{boggs1995sequential,
  title={Sequential quadratic programming},
  author={Boggs, Paul T and Tolle, Jon W},
  journal={Acta numerica},
  volume={4},
  pages={1--51},
  year={1995},
  publisher={Cambridge University Press}
}

@article{birgin2000nonmonotone,
  title={Nonmonotone spectral projected gradient methods on convex sets},
  author={Birgin, Ernesto G and Mart{\'\i}nez, Jos{\'e} Mario and Raydan, Marcos},
  journal={SIAM Journal on Optimization},
  volume={10},
  number={4},
  pages={1196--1211},
  year={2000},
  publisher={SIAM}
}

@article{gomes2009spectral,
  title={Spectral projected gradient method with inexact restoration for minimization with nonconvex constraints},
  author={Gomes-Ruggiero, M{\'a}rcia A and Mart{\'\i}nez, Jos{\'e} Mario and Santos, Sandra Augusta},
  journal={SIAM Journal on Scientific Computing},
  volume={31},
  number={3},
  pages={1628--1652},
  year={2009},
  publisher={SIAM}
}

@article{hubert1985comparing,
  title={Comparing partitions},
  author={Hubert, Lawrence and Arabie, Phipps},
  journal={Journal of classification},
  volume={2},
  number={1},
  pages={193--218},
  year={1985},
  publisher={Springer}
}

@article{jain2013evolutionary,
  title={An evolutionary many-objective optimization algorithm using reference-point based nondominated sorting approach, part II: Handling constraints and extending to an adaptive approach},
  author={Jain, Himanshu and Deb, Kalyanmoy},
  journal={IEEE Transactions on evolutionary computation},
  volume={18},
  number={4},
  pages={602--622},
  year={2013},
  publisher={IEEE}
}

@article{BrandesDellingEtAl2008Modularity,
  author = {Brandes, Ulrik and Delling, Daniel and Gaertler, Marco and G{\"o}rke, Robert and Hoefer, Martin and Nikoloski, Zoran and Wagner, Dorothea},
  title = {On Modularity Clustering},
  journal = {IEEE Transactions on Knowledge and Data Engineering},
  year = {2008},
  volume = {20},
  number = {2},
  pages = {172--188},
  doi = {10.1109/TKDE.2007.190689}
}
